\documentclass[11pt]{article}

\usepackage[margin=0.88in]{geometry}
\usepackage{amsmath,amssymb,amsthm}
\usepackage{graphicx}
\usepackage{array}
\usepackage{xcolor}
\newif\ifshowrevisions
\showrevisionstrue
\definecolor{revisionblue}{RGB}{0,65,170}

\usepackage{placeins}
\usepackage[hidelinks]{hyperref}

\DeclareRobustCommand{\methodname}{\revisiontext{LMSC}}
\newtheorem{theorem}{Theorem}[section]
\newtheorem{lemma}{Lemma}[section]

\newtheorem{proposition}{Proposition}[section]
\newtheorem{corollary}{Corollary}[section]
\newtheorem{definition}{Definition}[section]
\newtheorem{remark}{Remark}

\usepackage{authblk}

\newcommand{\R}{\mathbb R}
\newcommand{\T}{\mathcal T}

\newcommand{\Lam}{\Lambda_{H,h}}
\newcommand{\LamK}{\Lambda_{K,h}}
\newcommand{\St}{\mathcal S_\theta}
\newcommand{\Sh}{\mathcal S_h}
\newcommand{\Rh}{R_h}
\newcommand{\Rt}{R_\theta}
\newcommand{\norm}[1]{\left\lVert #1\right\rVert}
\newcommand{\abs}[1]{\left\lvert #1\right\rvert}
\newcommand{\ip}[2]{\left\langle #1,#2\right\rangle}
\newcommand{\etas}{\eta_{\mathrm{solve}}}
\newcommand{\equad}{\varepsilon_{\mathrm{quad}}}
\newcommand{\elearnpt}[1]{e_{\mathrm{learn}}(#1)}
\newcommand{\erespt}[1]{e_{\mathrm{res}}(#1)}
\newcommand{\Csenspt}[1]{C_{\mathrm{sens}}(#1)}
\newcommand{\EFEM}{\mathcal E_{\mathrm{FEM}}}
\newcommand{\Eloc}{\mathcal E_{\mathrm{loc}}}
\newcommand{\Eglob}{\mathcal E_{\mathrm{glob}}}
\newcommand{\toprule}{\hline}
\newcommand{\midrule}{\hline}
\newcommand{\bottomrule}{\hline}
\newcounter{tracealgorithm}
\newcommand{\algbar}{\rule[-0.35ex]{0.35pt}{2.05ex}\hspace{0.65em}}
\newcommand{\algindentone}{\hspace*{0.7em}\algbar}

\newcommand{\safegraphics}[2][]{%
  \IfFileExists{#2}{\includegraphics[#1]{#2}}{%
    \fbox{\parbox[c][2.1in][c]{0.92\linewidth}{\centering
      Figure file not found:\\{\ttfamily #2}}}}}

\definecolor{Question}{RGB}{0,70,170}
\definecolor{Check}{RGB}{112,35,140}

\title{\bfseries{Learning Local Solution Maps for Nonlinear Finite Element Static Condensation}}
\author[1]{Junhao Huang}
\author[2]{Tak Shing Au Yeung}
\author[1]{Eric T. Chung}
\author[2]{Charles Cheung}
\author[2]{Simon See}
\affil[1]{Department of Mathematics, The Chinese University of Hong Kong, Shatin, Hong Kong}
\affil[2]{NVIDIA AI Technology Center (NVAITC), NVIDIA}
\date{}
\begin{document}
\maketitle

\begin{abstract}
In this paper, we consider strongly monotone quasilinear elliptic equations with gradient-dependent fluxes. Nonlinear static condensation reduces the number of globally coupled finite element unknowns, but requires repeated local nonlinear solves as the interface values change. To reduce this computational cost, we propose learned local-map static condensation (LMSC), a static condensation method that approximates these local solves using a neural operator trained on local finite element data.

The learned map takes prescribed subdomain boundary values as input and predicts the interior nodal values. It preserves the boundary values exactly. Adjacent subdomains share interface nodal values, so their local reconstructions define a conforming global finite element function. To determine these shared interface values, we derive an interface equation by testing the local finite element residuals against
variations of the learned reconstruction with respect to those values.

On matching Cartesian meshes, we prove that exact local solution
maps recover the fine-grid finite element solution computed with
the same quadrature rule. For learned maps, we establish a
conditional energy-norm error estimate that provides sufficient
conditions for mesh convergence. Numerical experiments with
potential fluxes demonstrate accuracy close to fine-grid FEM, with
fewer globally coupled unknowns and online speedups at matched
discretizations. Further experiments show that frozen local maps retain accuracy close to fine-grid FEM for unseen boundary data at fixed physics, while a coefficient-conditioned map also supports interpolation and modest extrapolation without retraining.
\end{abstract}


\section{Introduction}
\label{sec:introduction}

Nonlinear static condensation eliminates subdomain-interior unknowns
and reduces a finite element problem to an equation on subdomain
interfaces \cite{ToselliWidlund2005}. Related hybridized formulations
recover local variables from a coupled skeleton variable
\cite{CockburnEtAl2009}. For prescribed interface values, independent
local nonlinear solves determine the interior unknowns. These solves
must generally be repeated as the interface iterate changes, creating
a recurring computational cost. Nonlinear domain decomposition and
Schwarz methods provide established frameworks for solving the
resulting coupled problems \cite{CaiKeyes2002,DoleanEtAl2016}.
This setting motivates approximating the local solution maps while
retaining a coupling equation derived from the finite element
formulation.

Offline--online reduction offers several ways to approximate local
responses. Reduced-basis elements and optimal port spaces construct
reusable approximations for repeated component problems
\cite{HuynhEtAl2013,SmetanaPatera2016,BallaniEtAl2018}.
Generalized multiscale finite element methods construct local snapshot
and spectral spaces \cite{EfendievGalvisHou2013}, while residual-driven
enrichment and constraint energy minimization improve these spaces
through online correction or localized energy-minimizing constructions
\cite{ChungEfendievLeung2015,ChungEfendievLeung2018CEM,
ChungEfendievLeung2018Fast}. Multiscale mortar methods couple locally
resolved subdomains through interface spaces \cite{FuChung2019}.
These approaches reduce local or interface approximation spaces while
retaining a numerical global coupling problem.

Learning provides another way to approximate local responses.
DeepONet and Fourier neural operators learn nonlinear solution
operators \cite{LuEtAl2021,LiEtAl2021}, within the broader framework
of learning maps between function spaces \cite{KovachkiEtAl2023}.
Learning has also been used to predict multiscale discretizations
and coarse models
\cite{WangEtAl2019GMsFEM,WangEtAl2020DeepMultiscale},
approximate nonlinear downscaling operators
\cite{AuYeungEtAl2022}, and construct adaptive coarse spaces
\cite{chung2021learning}. Other applications include reduced models
for stochastic flow \cite{wang2022deep} and ray-based discretizations
for high-frequency wave problems \cite{yeung2022learning}.
Local neural operators and finite element operator networks further
explore reusable solution representations
\cite{LiEtAl2024LNO,LeeKoHong2025}.
For a local-to-global method, the learned approximation and the
equation coupling the local predictions must be specified together.

Existing constructions include learned Dirichlet-to-Neumann maps
\cite{BoutilierEtAl2025,LingYingZhou2026},
local operators for HDG skeleton problems \cite{DuStechmann2026},
and local solution maps coupled through domain decomposition
\cite{WangEtAl2022Mosaic,VemparalaEtAl2024,HuangEtAl2026,
WuEtAl2026,SecchiEtAl2026NEST}.
Hybrid finite element--operator formulations provide related
examples \cite{YinEtAl2022,WangEtAl2026Nonoverlap}.
Other directions include deep domain decomposition,
variational neural solvers, and learned interface conditions
\cite{LiXiangXu2020,KharazmiEtAl2021,TaghibakhshiEtAl2022}. However, these constructions differ from our method because their global equation is not the condensed conforming finite element trace equation considered below. 

In this paper, we propose LMSC, a static condensation method
based on learned local Dirichlet-to-solution maps.
Let \(\Omega\subset\R^d\) be a bounded domain. We consider
the quasilinear elliptic problem: find \(u\in H_0^1(\Omega)\)
such that
\begin{equation}
 \int_\Omega A(x,\nabla u)\cdot\nabla v\,dx
 =
 \int_\Omega fv\,dx
 \qquad\forall v\in H_0^1(\Omega),
 \label{eq:intro-weak}
\end{equation}
where \(f\) is a given source and \(A\) is Lipschitz continuous
and strongly monotone with respect to the solution gradient.

It is a parametric neural operator, trained solely on local
finite element data and shared across subdomains, maps prescribed
boundary traces to local nodal solutions.
Here, a \emph{trace} denotes the finite element values on subdomain
boundaries. The learned map preserves these values exactly.
On matching Cartesian \(Q_1\) meshes, shared interface nodal values
therefore produce a conforming global reconstruction.
The interface equation tests local quadrature-FEM residuals against
variations of the learned reconstruction with respect to the traces.
Equivalently, each nodal residual is multiplied by the transpose
of the reconstruction Jacobian.

Like NOEM \cite{OuyangEtAl2026}, LMSC embeds learned local maps in FEM. Its residual-based formulation recovers
fine-grid FEM with exact local maps and provides conditional
error estimates without requiring a potential.
For potential problems, differentiating the nodal quadrature-FEM
energy on a learned reconstruction gives the same residual pullback.
Our focus is the conforming trace formulation, its exact
static-condensation limit, and the stability-based comparison
between the learned and ideal equations.

The main contributions are: (i) a local solution-map approximation that preserves interface values exactly and is coupled through the conforming FEM residual; (ii) a perturbation analysis that transfers stability from exact nonlinear static condensation to an error bound for a computed learned reconstruction; and (iii) numerical tests of accuracy, error diagnostics, interface equations, online cost, and reuse. The analysis covers strongly monotone fluxes without requiring a potential; the experiments use potential fluxes.

The paper is organized as follows.
Section~\ref{sec:model} introduces the model and discrete spaces,
and Section~\ref{sec:local-maps} develops the local maps and trace
equation.
Section~\ref{sec:theory} presents the analysis, followed by
the nonlinear solver in Section~\ref{sec:algorithm}.
Section~\ref{sec:experiments} reports the numerical results,
and Section~\ref{sec:conclusion} concludes.

\section{Nonlinear problem and fine-grid finite elements}
\label{sec:model}

Let $\Omega\subset\R^d$, $d=2$ or $3$, be a rectangular domain, and let $V=H_0^1(\Omega)$.
For a given source $f\in L^2(\Omega)$, we seek $u\in V$ satisfying
\begin{equation}
  \int_\Omega A(x,\nabla u)\cdot\nabla v\,dx
  =
  \int_\Omega f v\,dx
  \qquad\forall v\in V.
  \label{eq:weak}
\end{equation}
The analysis covers dimensions $2$ and $3$, while the numerical experiments in Section~\ref{sec:experiments} concern $d=2$. The flux $A$ is assumed to be Carath\'eodory and continuously differentiable in its second argument, with $A(\cdot,0)\in L^2(\Omega;\R^d)$.
There are mesh-independent constants $0<m\le L$ such that, for almost every $x$ and all $\xi,\zeta\in\R^d$,
\begin{align}
 (A(x,\xi)-A(x,\zeta))\cdot(\xi-\zeta)
 &\ge m\abs{\xi-\zeta}^2,
 \label{eq:monotone}\\
 \abs{A(x,\xi)-A(x,\zeta)}
 &\le L\abs{\xi-\zeta}.
 \label{eq:lipschitz}
\end{align}
We define the energy semi-norm
\begin{equation*}
  \norm{v}_a:=\norm{\nabla v}_{L^2(\Omega)}.
\end{equation*}
Standard monotone-operator theory implies that \eqref{eq:weak} has a unique weak solution.

To allow for varying problem data, let $\mathcal P$ be a
parameter set. For each $\rho\in\mathcal P$,
$(A_\rho,f_\rho)$ satisfy the preceding assumptions and
denote the corresponding weak solution by $u_\rho$.
Unless otherwise stated, $\rho$ is fixed and parameter
dependence is suppressed.

\begin{figure}[!htbp]
  \centering
  \includegraphics[width=0.78\textwidth]{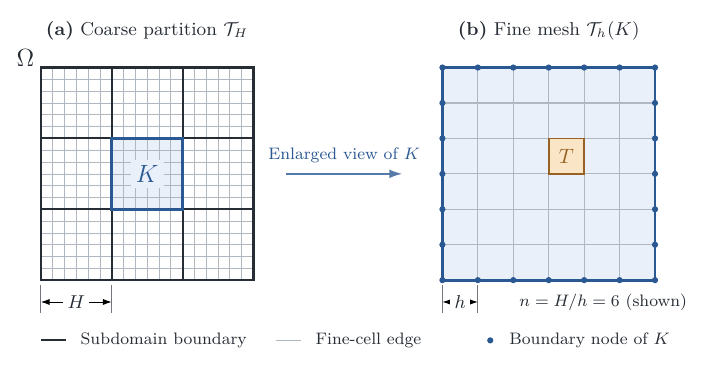}
\caption{Coarse partition $\mathcal T_H$ and an enlarged local
fine mesh $\mathcal T_h(K)$, with subdomain size $H$ and
fine-cell size $h=H/n$.}
  \label{fig:coarse-fine-grid}
\end{figure}

Let $\T_H$ be a Cartesian partition of $\Omega$ into subdomains of side length
$H$.  Each cell $K\in\T_H$ is subdivided into a uniform Cartesian mesh
$\T_h(K)$, with $n=H/h\in\mathbb N$ rectangular cells per coordinate
direction.  These meshes coincide on every common subdomain interface.  Denote $\T_h=\bigcup_{K\in\T_H}\T_h(K)$. Figure~\ref{fig:coarse-fine-grid} illustrates the subdomain
partition and the matching local fine meshes.

For a cell \(T\in\T_h(K)\), let
\(F_T:\widehat T=(-1,1)^d\to T\) be the affine coordinate map.
Write \(\widehat x=(\widehat x_1,\ldots,\widehat x_d)\)
for the reference coordinates, so that
\(\widehat x=F_T^{-1}(x)\) for \(x\in T\), and define
\begin{equation}
 \mathcal Q_1(T)
 =
 \left\{
 \widehat v\circ F_T^{-1}:
 \widehat v\in
 \operatorname{span}
 \left\{
 \prod_{i=1}^d\widehat x_i^{\alpha_i}:
 \alpha_i\in\{0,1\}
 \right\}
 \right\}.
 \label{eq:q1-cell-space}
\end{equation}
These functions are bilinear in two dimensions and trilinear in three, with
vertex degrees of freedom.
\\
The local conforming finite element space is
\begin{equation*}
 V_{K,h}
 =
 \{v\in C^0(\overline K):v|_T\in\mathcal Q_1(T)
 \text{ for every }T\in\T_h(K)\}.
\end{equation*}
And the global conforming finite element space is
\begin{equation}
 V_h
 =
 \{v_h\in C^0(\overline\Omega):
 v_h|_K\in V_{K,h}\ \forall K\in\T_H,\quad
 v_h=0\text{ on }\partial\Omega\}.
 \label{eq:global-fem-space}
\end{equation}
For $v_h\in V_{K,h}$, let $\gamma_{\partial K}v_h:=v_h|_{\partial K}$ denote its trace.
The local trace space is
\begin{equation*}
  \LamK := \gamma_{\partial K}V_{K,h} =\{v_h|_{\partial K}:v_h\in V_{K,h}\}.
\end{equation*}

For each $K\in\mathcal T_H$, let $\lambda_K\in\Lambda_{K,h}$
denotes the local boundary trace of $K$. Collecting all these local traces into
$\lambda=(\lambda_K)_{K\in\mathcal T_H}$, then we could define the
compatible global trace space by


\begin{equation}
  \Lam =
  \left\{
    \lambda\in\prod_{K\in\T_H}\LamK
    \ \middle|\
    \lambda_K=\lambda_{K'}\text{ on }\partial K\cap\partial K',
    \quad
    \lambda_K=0\text{ on }\partial K\cap\partial\Omega
  \right\}.
  \label{eq:trace-space}
\end{equation}
The first condition holds for every pair of distinct subdomains $K,K'\in\T_H$ with nonempty boundary intersection.
The second holds for every $K\in\T_H$.

To extract the boundary trace on each subdomain, we use the
restriction operator $P_K:\Lam\to\LamK$, given by
$P_K\lambda=\lambda_K$. These local traces provide the boundary data for the subdomain problems, whose discrete formulation we introduce next.


To formulate these subdomain problems, we introduce discrete
counterparts of the flux and source terms. For a fixed finite element discretization, let
\begin{equation*}
 \mathcal A_{K,h}:V_{K,h}\times V_{K,h}\to\R, \qquad
 F_{K,h}:V_{K,h}\to\R
\end{equation*}
be the local discrete form associated with the flux $A$ and the local load functional associated with $f$.
The form $\mathcal A_{K,h}$ is nonlinear in its first argument and linear in its second argument, and $F_{K,h}$ is linear.

Summing the local contributions yields the global discrete forms
\begin{equation}
 \mathcal A_h(w_h;v_h) =\sum_{K\in\T_H}\mathcal A_{K,h}(w_h;v_h),
 \qquad
 F_h(v_h)=\sum_{K\in\T_H}F_{K,h}(v_h).
 \label{eq:assembled-quadrature-forms}
\end{equation}
Their concrete realization and the assumptions used in the analysis are specified in Section~\ref{sec:theory}.

\section{Local Dirichlet maps and trace coupling}
\label{sec:local-maps}

A local Dirichlet solution map takes the boundary nodal values on a subdomain and returns the corresponding local FEM solution, including its interior nodal values. We call the map obtained from an exact local nonlinear FEM solve the \emph{exact} or \emph{ideal} map. Its learned approximation has the same input and output spaces. Here are some notations we may use below. 

\begin{center}
\begin{tabular}{p{0.23\linewidth}p{0.67\linewidth}}
\hline
Symbol & Meaning \\\hline
$H$, $h$ & Subdomain size and fine-cell size \\
$\lambda$, $P_K\lambda$ & Shared global interface values and their restriction to $\partial K$ \\
$S_{K,h}$, $S_{K,h,\theta}$ & Exact and learned local FEM solution maps at fixed physics  \\
$\Sh$, $\St$ & Assembled exact and learned FEM reconstructions \\
$\Rh$, $\Rt$ & Exact condensed and learned trace residuals \\
$E_K$, $E_{K,h}$ & Boundary lifting used in the network construction, and harmonic lifting used later to measure trace errors \\
\hline
\end{tabular}
\end{center}

\paragraph{Connection with static condensation.}
For a global trace \(\lambda\), set \(\lambda_K=P_K\lambda\).
Split the local FEM nodal vector into interior values \(u_{I}\)
and boundary values \(\lambda_K\). Let \([\cdot]_I\) extract the interior nodal values. Write the local residual in block form and define the interior solution
maps by
\[
 \mathbf f_K(u_I,\lambda_K)
 =
 \begin{pmatrix}
  \mathbf f_{K,I}(u_I,\lambda_K)\\
  \mathbf f_{K,B}(u_I,\lambda_K)
 \end{pmatrix},
 \qquad
 \begin{aligned}
  S_{K,h}^{I}(\lambda_K)
  &= [S_{K,h}(\lambda_K)]_I,\\
  S_{K,h,\theta}^{I}(\lambda_K)
  &= [S_{K,h,\theta}(\lambda_K)]_I.
 \end{aligned}
\]

Exact static condensation determines
\(u_{I}=S_{K,h}^{I}(\lambda_K)\) by solving
\(\mathbf f_{K,I}(u_{I},\lambda_K)=0\).
The learned map replaces $S_{K,h}^{I}$ by $S_{K,h,\theta}^{I}$, while keeping the boundary values
unchanged Its trace residual is
\[
 R_{\theta,K}(\lambda_K)=
 \mathbf f_{K,B}
 \bigl(S_{K,h,\theta}^{I}(\lambda_K),\lambda_K\bigr)+
 [DS_{K,h,\theta}^{I}]^T
 \mathbf f_{K,I}
 \bigl(S_{K,h,\theta}^{I}(\lambda_K),\lambda_K\bigr).
\]
The second term accounts for the generally nonzero interior residual of the learned field. For the exact map, this term vanishes and the usual condensed boundary residual is recovered. The variational forms of the exact and learned trace residuals are
given in \eqref{eq:ideal-residual} and \eqref{eq:variational-residual},
respectively.

\subsection{Ideal finite element Dirichlet maps}
\label{sec:ideal}
To formulate the global finite element problem in terms of
interface traces, we first express the local solutions as
functions of their prescribed boundary data. For each
subdomain $K$, define the local Dirichlet map
\[
S_{K,h}:\Lambda_{K,h}\to V_{K,h},
\qquad
\lambda_K\mapsto u_{K,h},
\]
where $u_{K,h}\in V_{K,h}$ satisfies $u_{K,h}|_{\partial K}=\lambda_K$ and the local form
\begin{equation}
\begin{aligned}
\mathcal A_{K,h}(u_{K,h};w_h)&=F_{K,h}(w_h)
\qquad\forall w_h\in V_{K,h}\cap H_0^1(K).
 \label{eq:local-fem}
\end{aligned}
\end{equation}

We will prove that each local problem has a unique solution and that its Jacobian on zero-trace variations is invertible in Section \ref{sec:theory}. The finite-dimensional implicit-function theorem then gives $S_{K,h}\in C^1(\LamK;V_{K,h})$. These local solutions provide the reference fields used to construct the learned maps.

The local problems \eqref{eq:local-fem} enforce the equations associated with interior nodes, while those associated with shared interface nodes determine the common trace $\lambda$. For each $\lambda\in\Lam$, we assemble the local solutions into the global reconstruction


\begin{equation}
 \Sh(\lambda)|_K=S_{K,h}(P_K\lambda).
 \label{eq:ideal-reconstruction}
\end{equation}
To impose the remaining interface equations, let $\mu\in\Lam$ and choose any discrete lifting $v_\mu\in V_h$ with trace $\mu$.
The ideal trace residual is then defined by
\begin{equation}
 \ip{\Rh(\lambda)}{\mu}
 =
 \mathcal A_h(\Sh(\lambda);v_\mu)-F_h(v_\mu).
 \label{eq:ideal-residual}
\end{equation}
The definition is independent of the lifting by \eqref{eq:local-fem}.
And the existence and uniqueness of the solution to
$R_h(\lambda)=0$ will be established in Section \ref{sec:theory}.


\subsection{Boundary-exact learned local Dirichlet maps}
\label{sec:learned}

To keep the assembled approximation conforming, we preserve
the prescribed trace exactly by combining a fixed trace
lifting with a learned correction that vanishes on the
subdomain boundary. Let $\widehat K=(-1,1)^d$ and $\widehat x=(\widehat x_1,\ldots,\widehat x_d)$.
We identify functions on $K$ with their pullbacks to $\widehat K$ under the affine coordinate map. Fix a linear trace lifting
\begin{equation*}
  E_K:\LamK\longrightarrow V_{K,h},
  \qquad
  \gamma_{\partial K}E_K\lambda_K=\lambda_K.
\end{equation*}

In two dimensions, we construct the lifting \(E_K\) by Coons
interpolation of the four edge traces. Set $t=(\widehat x_1+1)/2$ and $s=(\widehat x_2+1)/2$.
Let $g_L,g_R,g_B,g_T$ denote the piecewise-linear traces on the left, right, bottom, and top edges, parameterized on $[0,1]$.
With corner values $\lambda_{BL},\lambda_{BR},\lambda_{TR},\lambda_{TL}$, the lifting is
\begin{align}
  E_K(\lambda_K,\widehat x) ={}&(1-t)g_L(s)+tg_R(s)+(1-s)g_B(t)+sg_T(t)
  \nonumber\\
  &-\bigl[(1-t)(1-s)\lambda_{BL} +t(1-s)\lambda_{BR} +ts\lambda_{TR}+(1-t)s\lambda_{TL}\bigr].
  \label{eq:coons-extension}
\end{align}
This expression is linear in $\lambda_K$, bilinear on each fine cell, and reproduces all four edge traces.

To correct the interior field without changing the prescribed trace,
we multiply the network output \(\mathcal N_{\theta,K}\) by the function
\[
 b(\widehat x)=\prod_{i=1}^d(1-\widehat x_i^2),
 \qquad b|_{\partial\widehat K}=0.
\]
The resulting local model is
\begin{equation}
 \mathcal U_{\theta,K}(\rho,\lambda_K,\widehat x)
 =
 E_K(\lambda_K,\widehat x)
 +
 b(\widehat x)\mathcal N_{\theta,K}(\rho,\lambda_K,\widehat x).
 \label{eq:model}
\end{equation}
Here \(\mathcal N_{\theta,K}\) is continuous in \(\widehat x\) on
\(\overline{\widehat K}\) and differentiable with respect to \(\lambda_K\).
Because the correction \(b\mathcal N_{\theta,K}\) vanishes on
\(\partial\widehat K\), the local model inherits the prescribed trace
from \(E_K\):
\begin{equation}
 \left.\mathcal U_{\theta,K}(\rho,\lambda_K)\right|_{\partial K}
 = \lambda_K.
 \label{eq:hard-trace}
\end{equation}
The construction can be applied in both two and three dimensions with any
trace-preserving linear lifting \(E_K\). The analysis uses this trace
identity and the derivatives of the local map with respect to \(\lambda_K\).
For the branch--trunk architecture used in the experiments, is specified in
Section~\ref{sec:test-problems}.

We evaluate the continuous local model \(\mathcal U_{\theta,K}\)
at the fine-grid nodes to construct its \(Q_1\) interpolant.
The FEM residuals and error estimates are both formulated in terms
of this interpolant rather than the continuous model itself. We therefore apply the nodal interpolation operator
$I_{K,h}:C^0(\overline K)\to V_{K,h}$, characterized by
\begin{equation*}
  (\mathcal I_{K,h}v)(x_i)=v(x_i)
  \quad\text{at every node }x_i\text{ of }\T_h(K).
\end{equation*}
The learned finite element Dirichlet map is
\begin{equation}
  S_{K,h,\theta}^\rho(\lambda_K) = \mathcal I_{K,h}
  \mathcal U_{\theta,K}(\rho,\lambda_K)
  \in V_{K,h}.
  \label{eq:nodal-reconstruction}
\end{equation}
Nodal interpolation preserves the prescribed finite element trace, hence
  $\gamma_{\partial K}S_{K,h,\theta}^\rho(\lambda_K) =\lambda_K. $ \\
The superscript $\rho$ is suppressed when the parameter is fixed.

\subsection{Local finite element data}
To avoid repeated local nonlinear solves during the global
trace iteration, we design a machine learning method to predict local
finite element solutions from boundary traces and physics
parameters. The learned maps are trained offline using
solutions of local Dirichlet problems and then evaluated
in place of the corresponding local solves during online
computation.

The training data consist of local parameter--trace--solution triples $\{(\rho^{(j)},\lambda_{K_j}^{(j)}, S_{K_j,h}^{\rho^{(j)}}(\lambda_{K_j}^{(j)}))\}_{j=1}^N$. Here \(K_j\in\mathcal T_H\) denotes the subdomain associated with the \(j\)-th training sample.
The training samples may involve different parameter values
$\rho^{(j)}$. For training at a fixed parameter $\rho$,
we take $\rho^{(j)}=\rho$ for all $j$. Let $X_{K,h}$ denote the finite element nodes on $K$. And the empirical nodal loss is
\begin{equation}
  \widehat{\mathcal L}_{\rm value}(\theta) =
  \frac{1}{N}\sum_{j=1}^N\frac{1}{|X_{K_j,h}|}
  \sum_{x\in X_{K_j,h}}
  \abs{
    S_{K_j,h,\theta}^{\rho^{(j)}}(\lambda_{K_j}^{(j)})(x) -
    S_{K_j,h}^{\rho^{(j)}}(\lambda_{K_j}^{(j)})(x)
  }^2.
  \label{eq:training-loss}
\end{equation}
Training details are given in Section~\ref{sec:test-problems}. No global fine-grid solution is used.

\subsection{Learned FEM trace equation}
\label{sec:global}

\begin{figure}[!htb]
\centering
\safegraphics[width=\linewidth]{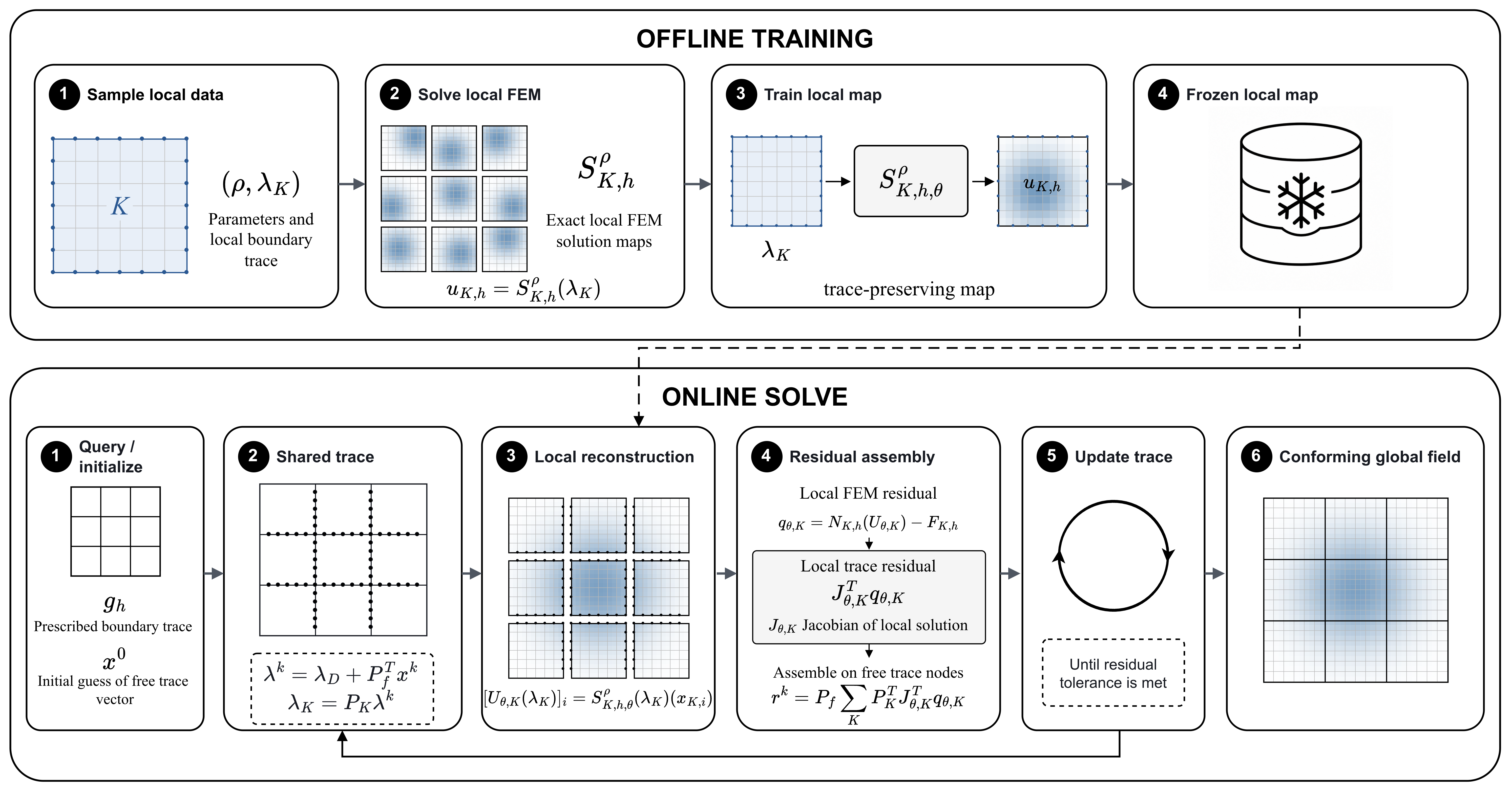}
\caption{LMSC workflow. 
Local Dirichlet solutions train trace-preserving maps, which are coupled through the assembled trace residual. Here $g_h$ is the prescribed discrete exterior trace, $\lambda_D$ stores its nodal values with zeros at free trace entries,and $P_f$ selects the free entries.The vectors $x^k$ and $r^k$ denote the free trace iterate and itsresidual, with initial guess $x^0$. The online solver is described in Section~\ref{sec:algorithm}.
}
\label{fig:ldfem-workflow}
\end{figure}

Once the local maps have been trained, the remaining online unknown is the shared interface trace. We now construct the residual equation that couples the local predictions.

At fixed $\rho$, the assembled reconstruction and its variation in a trace direction $\mu\in\Lam$ are
\begin{equation}
 \St(\lambda)|_K=S_{K,h,\theta}(P_K\lambda), \qquad z_{\theta,\mu}(\lambda)=D\St(\lambda)[\mu].
 \label{eq:learned-reconstruction-sensitivity}
\end{equation}

All derivatives with respect to the trace are derivatives of finite-dimensional nodal maps. Differentiability of the local learned maps implies differentiability of $\St$, since interpolation and assembly are linear.

Let $U_{\theta,K}(\lambda_K)$ be the nodal coefficient vector of $S_{K,h,\theta}^\rho(\lambda_K)$.  
Denote \(n_K=\dim V_{K,h}\), let $\{\varphi_{K,i}\}_{i=1}^{n_K}$ be the local nodal basis and $u_U=\sum_{i=1}^{n_K}U_i\varphi_{K,i}$. The local discrete form and load have the nodal representations
\begin{equation}
 [N_{K,h}(U)]_i =\mathcal A_{K,h}(u_U;\varphi_{K,i}), \qquad
 [\mathbf F_{K,h}]_i =F_{K,h}(\varphi_{K,i}). \label{eq:nodal-fem-residual}
\end{equation}
Evaluating the FEM residual at the learned nodal field gives
\(q_{\theta,K}\). Differentiating the nodal map \(U_{\theta,K}\)
with respect to its trace input \(\lambda_K\) gives the Jacobian
\(J_{\theta,K}\):
\begin{equation}
 q_{\theta,K}(\lambda_K) = N_{K,h}(U_{\theta,K}(\lambda_K))-\mathbf F_{K,h},
 \qquad
 J_{\theta,K}(\lambda_K) = \frac{\partial U_{\theta,K}}{\partial\lambda_K}.
 \label{eq:defect-jacobian}
\end{equation}
Variations of the trace induce nodal variations through
$J_{\theta,K}$. Testing the nodal residual against these
variations gives the local trace residual and its global
assembly:
\begin{align}
 R_{\theta,K}(\lambda_K)
 &=J_{\theta,K}(\lambda_K)^Tq_{\theta,K}(\lambda_K),
 \label{eq:local-trace-residual}\\
 \Rt(\lambda)
 &=\sum_{K\in\T_H}P_K^TR_{\theta,K}(P_K\lambda).
 \label{eq:global-trace-residual}
\end{align}
For fixed learned parameters $\theta$, the online problem is to find $\lambda\in\Lam$ such that
\begin{equation}
  \Rt(\lambda)=0
  \quad\text{on the free trace degrees of freedom}.
  \label{eq:online-problem}
\end{equation}
We denote the computed trace by $\lambda_\theta$, obtained
by solving $\Rt(\lambda)=0$ to a prescribed residual tolerance
$\eta_{\mathrm{solve}}$. The precise stopping criterion
is specified in \eqref{eq:solve-error} in Section \ref{sec:theory}.
By definition \eqref{eq:defect-jacobian}, at a given trace $\lambda_K$, a perturbation
$\delta\lambda_K$ induces the nodal variation
$J_{\theta,K}(\lambda_K)\delta\lambda_K$.
Therefore, \eqref{eq:local-trace-residual} gives
\[
R_{\theta,K}(\lambda_K)=0
\quad\Longleftrightarrow\quad
q_{\theta,K}(\lambda_K)^T
J_{\theta,K}(\lambda_K)\delta\lambda_K=0
\quad\text{for all }\delta\lambda_K.
\]
Since these induced variations need not span the full nodal
space, $R_{\theta,K}(\lambda_K)=0$ need not imply
$q_{\theta,K}(\lambda_K)=0$.

For a trace direction $\mu$, differentiation of the reconstruction gives
$z_{\theta,\mu}=D\St(\lambda)[\mu]$, and by the chain rule, $J_{\theta,K}(P_K\lambda)P_K\mu$ is the nodal coefficient vector of $z_{\theta,\mu}|_K$. Hence
\begin{align}
 \ip{\Rt(\lambda)}{\mu}
 &=
 \sum_K
 \left[J_{\theta,K}(P_K\lambda)P_K\mu\right]^T
 q_{\theta,K}(P_K\lambda)
 \nonumber\\
 &=
 \sum_K\left[
 \mathcal A_{K,h}
 \bigl(\St(\lambda)|_K;z_{\theta,\mu}|_K\bigr)
 -
 F_{K,h}(z_{\theta,\mu}|_K)
 \right].
 \label{eq:variational-residual}
\end{align}
Differentiating the hard trace condition \eqref{eq:hard-trace} gives $z_{\theta,\mu}(\lambda)|_{\partial K}=P_K\mu$.

Figure~\ref{fig:ldfem-workflow} summarizes the construction of the local
Dirichlet-map approximation and the assembled nonlinear trace equation.

\section{Consistency, stability, and error analysis}
\label{sec:theory}

Section~\ref{sec:model} introduced the discrete forms without specifying their numerical integration. For the analysis, we now specify a quadrature realization of these forms. Numerical integration affects the discrete operator and must therefore be included in the stability and consistency estimates. To separate
discretization and quadrature errors from errors due to learning and
the trace solve, we compare the weak solution, the ideal discrete
solution, and the conforming learned reconstruction.

\paragraph{Main estimate and proof strategy.}
Under the assumptions of Theorem~\ref{thm:main}, the estimate has the schematic form
\[
\begin{split}
\norm{u-u^\theta_{H,h}}_a\lesssim{}&
\underbrace{h|u|_{H^2(\Omega)}}_{\text{FEM approximation}}
+\underbrace{e_{\mathrm{learn}}(\lambda_\theta)}_{\text{local map error}}
+\underbrace{\varepsilon_{\mathrm{quad}}(u;h)}_{\text{quadrature consistency}}\\
&+\underbrace{e_{\mathrm{res}}(\lambda_\theta)}_{\text{trace residual discrepancy}}
+\underbrace{\eta_{\mathrm{solve}}}_{\text{algebraic error}}.
\end{split}
\]
The hidden constants depend on the flux monotonicity, Lipschitz continuity, interpolation, and quadrature stability. First, we will prove that exact local elimination is equivalent to the fine-grid FEM problem and inherits its stability. Next, we estimate the trace perturbation caused by replacing the exact local maps. Finally, we combine this estimate with the FEM discretization and local reconstruction errors.

The estimate is conditional: it applies to a computed trace where the learned reconstruction is differentiable and the algebraic residual tolerance is satisfied. It does not establish convergence of the nonlinear solver. The local map error and residual discrepancy require exact local FEM solves for evaluation, while the quadrature defect requires additional consistency information. The online stopping criterion controls the residual of the learned equation, rather than the total solution error.

\subsection{Quadrature-discrete forms}

Let $F_T:\widehat T\to T$ be the affine map from the reference cell to a fine cell. We choose a reference quadrature rule $\{(\widehat x_r,\omega_r)\}_{r=1}^{n_Q}$, where $n_Q$ is the total number of nodes and the weights are positive.
On each fine cell, we define
\begin{equation}
 Q_T[g] = |\det DF_T| \sum_{r=1}^{n_Q}\omega_r g(F_T\widehat x_r),
 \qquad \omega_r>0. \label{eq:cell-quadrature}
\end{equation}
The local and global rules are
\begin{equation*}
 Q_K=\sum_{T\in\T_h(K)}Q_T, \qquad Q_h=\sum_{K\in\T_H}Q_K.
\end{equation*}

Let $\mathcal X_{Q,h} =\{F_T\widehat x_r:T\in\T_h,\ 1\le r\le n_Q\}$ be the physical quadrature nodes.
Since the continuous data are specified only almost everywhere, we prescribe discrete data
\begin{equation*}
 f_{Q,h}:\mathcal X_{Q,h}\to\R, \qquad A_{Q,h}:\mathcal X_{Q,h}\times\R^d\to\R^d,
\end{equation*}
approximating $f$ and $A$.

For every $x\in\mathcal X_{Q,h}$ and $\xi,\zeta\in\R^d$, we assume
\begin{equation}
 \begin{gathered}
 A_{Q,h}(x,\cdot)\in C^1(\R^d;\R^d),\\
 \bigl(A_{Q,h}(x,\xi)-A_{Q,h}(x,\zeta)\bigr) \cdot(\xi-\zeta) \ge m\abs{\xi-\zeta}^2,\\
 \abs{A_{Q,h}(x,\xi)-A_{Q,h}(x,\zeta)} \le L\abs{\xi-\zeta}.
 \end{gathered}
 \label{eq:quadrature-node-data}
\end{equation}
The constants are uniform in the mesh and quadrature nodes.

For this realization, the local discrete forms are
\begin{align}
 \mathcal A_{K,h}(w_h;v_h) &= Q_K\!\left[ A_{Q,h}(x,\nabla w_h)\cdot\nabla v_h \right], \label{eq:local-quadrature-form}\\
 F_{K,h}(v_h) &= Q_K[f_{Q,h}v_h]. \label{eq:local-quadrature-load}
\end{align}
Their global assembly is \eqref{eq:assembled-quadrature-forms}. The same realization is used in the ideal local problems and the learned trace residual. For comparison, the exact forms are
\begin{equation}
 \mathcal A(w;v) =\int_\Omega A(x,\nabla w)\cdot\nabla v\,dx, \qquad F(v)=\int_\Omega fv\,dx.
 \label{eq:exact-forms}
\end{equation}
The consistency functional \eqref{eq:quadrature-consistency} measures the discrepancy between these exact forms and their discrete counterparts.

In quadrature expressions below, we abbreviate $A_{Q,h}$ and $f_{Q,h}$ by $A$ and $f$. In exact integrals, these symbols retain their continuous meanings.
The quadrature energy norm and its local counterpart are
\begin{align*}
 \norm{v_h}_{a,h}^2&=Q_h[\abs{\nabla v_h}^2].
\qquad \norm{v_h}_{a,h,K}^2=Q_K[\abs{\nabla v_h}^2].
 \label{eq:quadrature-energy-norm}
\end{align*}
We write
$\norm{v}_{a,K}=\norm{\nabla v}_{L^2(K)}$ for the exact local semi-norm.
To convert discrete energy estimates into estimates in the
exact energy seminorm, we assume that the mesh and quadrature
rule satisfy the uniform stability bound
\begin{equation}
 c_Q\norm{v_h}_a
 \le \norm{v_h}_{a,h}
 \qquad\forall v_h\in V_h,
 \label{eq:quadrature-norm-equivalence}
\end{equation}
with $c_Q>0$ independent of $h$ and $H$.  This is the only quadrature-norm
property used below.  If
$w_{K,h}\in V_{K,h}\cap H_0^1(K)$, its zero extension belongs to $V_h$,
hence
\begin{equation}
 c_Q\norm{w_{K,h}}_{a,K}
 \le \norm{w_{K,h}}_{a,h,K}.
 \label{eq:local-quadrature-coercivity}
\end{equation}
Thus the local Dirichlet problems and the quadrature-harmonic lifting are
coercive.  A Gauss quadrature rule that integrates
$\abs{\nabla v_h}^2$ exactly satisfies this bound with $c_Q=1$.
Exactness for the gradient seminorm does not imply exactness for the nonlinear form or the load.
Their consistency error is measured by \eqref{eq:quadrature-consistency}.
Positivity and the uniform nodal conditions in \eqref{eq:quadrature-node-data} imply
\begin{align}
 \mathcal A_h(w_h;w_h-z_h)-\mathcal A_h(z_h;w_h-z_h)
 &\ge m\norm{w_h-z_h}_{a,h}^2,
 \label{eq:quadrature-monotonicity}\\
 \abs{\mathcal A_h(w_h;v_h)-\mathcal A_h(z_h;v_h)}
 &\le L\norm{w_h-z_h}_{a,h}\norm{v_h}_{a,h}.
 \label{eq:quadrature-lipschitz}
\end{align}

\subsection{Stability of the ideal trace equation}

To transfer stability from the finite element fields to
their traces, we measure each trace through its
minimum-energy lifting. For each $K$, set
$V_{K,h}^0:=V_{K,h}\cap H_0^1(K)$ and define the
quadrature-harmonic lifting
$E_{K,h}:\Lambda_{K,h}\to V_{K,h}$ by
\begin{equation}
\left.E_{K,h}\lambda_K\right|_{\partial K}=\lambda_K,
\qquad
Q_K[\nabla E_{K,h}\lambda_K\cdot\nabla w_h]=0,
\qquad\forall w_h\in V_{K,h}^0
\label{eq:quadrature-harmonic-lift}
\end{equation}
The quadrature bilinear form is positive definite on
$V_{K,h}^0$, so the lifting is uniquely determined
and depends linearly on the prescribed trace.
For any $v_h\in V_{K,h}$ with trace $\lambda_K$,
orthogonality gives
\begin{equation}
\norm{v_h}_{a,h,K}^2
=
\norm{E_{K,h}\lambda_K}_{a,h,K}^2
+
\norm{v_h-E_{K,h}\lambda_K}_{a,h,K}^2 \ge \norm{E_{K,h}\lambda_K}_{a,h,K}^2
\label{minize eneryge}
\end{equation}
Hence $E_{K,h}\lambda_K$ minimizes the quadrature Dirichlet
energy among all discrete liftings of $\lambda_K$.

From the local lifting $E_{K,h}$, we define the assembled global lifting $E_h:\Lambda_{H,h}\to V_h$ by
\begin{equation*}
(E_h\lambda)|_K:=E_{K,h}(P_K\lambda)
\qquad\forall K\in\mathcal T_H.
\end{equation*}
On each shared interface $F=\partial K\cap\partial K'$, the
local liftings have identical traces because
\begin{equation*}
\left.E_{K,h}(P_K\lambda)\right|_F
=
\left.P_K\lambda\right|_F
=
\left.P_{K'}\lambda\right|_F
=
\left.E_{K',h}(P_{K'}\lambda)\right|_F.
\end{equation*}
The local liftings have matching interface traces and vanish
on $\partial\Omega$, so their assembly lies in $V_h$.
Thus $E_h:\Lambda_{H,h}\to V_h$ is a well-defined linear,
trace-preserving global lifting.

Equip the free trace space and its dual with
\begin{equation}
\begin{aligned}
\norm{\lambda}_{\Lambda,h}^2
&:=
\sum_K\norm{E_{K,h}(P_K\lambda)}_{a,h,K}^2
=
\norm{E_h\lambda}_{a,h}^2,\\
\norm{g}_{\Lambda,h,\ast}
&:=
\sup_{0\ne\mu\in\Lambda_{H,h}}
\frac{|\ip{g}{\mu}|}{\norm{\mu}_{\Lambda,h}},
\qquad g\in\Lambda_{H,h}^{\ast}.
\end{aligned}
\end{equation}
By the lower quadrature bound and Poincar\'e inequality,
$\norm{\lambda}_{\Lambda,h}=0$ implies $E_h\lambda=0$
and hence $\lambda=0$.
Thus $\norm{\cdot}_{\Lambda,h}$ is an energy-scaled trace norm.

\begin{lemma}[Inherited stability of the ideal quadrature trace operator]
\label{lem:ideal-stability}
Under the discrete quadrature-data condition
\eqref{eq:quadrature-node-data} and the lower bound in
\eqref{eq:quadrature-norm-equivalence}, the following estimates hold for all $\lambda,\eta\in\Lam$:
\begin{align}
 \ip{\Rh(\lambda)-\Rh(\eta)}{\lambda-\eta}
 &\ge m\norm{\lambda-\eta}_{\Lambda,h}^2,
 \label{eq:trace-monotonicity}\\
 \norm{\Sh(\lambda)-\Sh(\eta)}_{a,h}
 &\le \frac{L}{m}\norm{\lambda-\eta}_{\Lambda,h}.
 \label{eq:reconstruction-lipschitz}
\end{align}
The constants are independent of the trace dimension.
\end{lemma}

\begin{proof}
Set $u_\lambda=\Sh(\lambda)$,
$u_\eta=\Sh(\eta)$, and $w=u_\lambda-u_\eta$. Then $w$ is a lifting of
$\lambda-\eta$.  Quadrature monotonicity \eqref{eq:quadrature-monotonicity} gives
\begin{equation}
\begin{aligned}
\left\langle R_h(\lambda)-R_h(\eta),\lambda-\eta\right\rangle
&=\left(\mathcal A_h(u_\lambda;w)-F_h(w)\right)-\left(\mathcal A_h(u_\eta;w)-F_h(w)\right)\\&=
\mathcal A_h(u_\lambda;w)-\mathcal A_h(u_\eta;w)
\\&=\mathcal A_h(u_\lambda;u_\lambda-u_\eta)-\mathcal A_h(u_\eta;u_\lambda-u_\eta)\\&\ge
m\left\|u_\lambda-u_\eta\right\|_{a,h}^{2}=m\|w\|_{a,h}^{2}
\end{aligned}
\label{eq:ideal-trace-strong-monotonicity}
\end{equation}
By \eqref{minize eneryge}, the quadrature-harmonic lifting minimizes the quadrature Dirichlet energy among all discrete lifting of the same trace.  Therefore
$\norm{\lambda-\eta}_{\Lambda,h}\le\norm{w}_{a,h}$, proving
\eqref{eq:trace-monotonicity}.

Let $e=E_h(\lambda-\eta)$ be the assembled quadrature-harmonic lifting of
$\lambda-\eta$.  Since $(w-e)|_K\in V_{K,h}^0$ , subtracting the local equations \eqref{eq:local-fem} testing with $(w-e)|_K$ yields
\begin{equation}
\begin{aligned}
     \mathcal A_h(u_\lambda;w-e)
 -\mathcal A_h(u_\eta;w-e)&=\sum_{K}\mathcal A_{K,h}(u_\lambda;w-e)
 -\sum_K\mathcal A_{K,h}(u_\eta;w-e)\\ &=\sum_K\left(F_{K,h}(w-e)-F_{K,h}(w-e)\right)=0.
\end{aligned}
\end{equation}
Decomposing $w=(w-e)+e$, using the preceding zero-trace
identity, and applying \eqref{eq:quadrature-monotonicity} and
\eqref{eq:quadrature-lipschitz}, together with
$\norm{e}_{a,h}=\norm{\lambda-\eta}_{\Lambda,h}$, we obtain
\begin{equation}
\begin{aligned}
m\norm{w}_{a,h}^{2}
&\le \mathcal A_h(u_\lambda;w)-\mathcal A_h(u_\eta;w) \\
&= \mathcal A_h(u_\lambda;e)-\mathcal A_h(u_\eta;e) \\
&\le L\norm{u_\lambda-u_\eta}_{a,h}\norm{e}_{a,h} \\
&= L\norm{w}_{a,h}\norm{\lambda-\eta}_{\Lambda,h}.
\end{aligned}
\end{equation}
If $\norm{w}_{a,h}=0$, the claim is immediate. Otherwise,
dividing the preceding inequality by $m\norm{w}_{a,h}$ and
recalling that $w=\Sh(\lambda)-\Sh(\eta)$ proves
\eqref{eq:reconstruction-lipschitz}.
\end{proof}

Strong monotonicity \eqref{eq:trace-monotonicity} is one of the key properties to give the uniqueness of a trace root.
To establish root existence, we use the following
finite-dimensional principle, which will also be applied
to the learned residual.

\begin{lemma}[Finite-dimensional outward-pointing principle]
\label{lem:outward-pointing}
Let $X$ be a finite-dimensional inner-product space, let $\|\cdot\|_X$ be its induced norm, let $r>0$, and let $G:\overline B_r(x_0)\to X^*$ be continuous. If
\begin{equation*}
 \ip{G(x)}{x-x_0}>0
 \qquad\text{for every }x\in\partial B_r(x_0),
\end{equation*}
then $G$ has a zero in $B_r(x_0)$.
\end{lemma}

\begin{proof}
Let $G^\sharp\in X$ be the Riesz representative of $G$.  If $G$ has no
zero, $T(x)=x_0-rG^\sharp(x)/\|G^\sharp(x)\|_X$ maps
$\overline B_r(x_0)$ into itself.  The finite-dimensional fixed-point
theorem \cite{Deimling1985} gives a fixed point $\bar x$.  It lies on the
boundary and satisfies
$\ip{G(\bar x)}{\bar x-x_0}=-r\|G^\sharp(\bar x)\|_X<0$, a contradiction.
\end{proof}

\begin{proposition}[Well-posedness and differentiability of local solution maps]
\label{prop:local-map-wellposed}
Assume \eqref{eq:quadrature-node-data} and \eqref{eq:quadrature-norm-equivalence}. For every $K$ and $\lambda_K\in\LamK$, the local problem \eqref{eq:local-fem} has a unique solution. Its solution map $S_{K,h}:\LamK\to V_{K,h}$ is continuously differentiable.
\end{proposition}
\begin{proof}
Let $V_{K,h}^0=V_{K,h}\cap H_0^1(K)$ and fix a linear trace lifting $E_K$. The local quadrature seminorm is a norm on $V_{K,h}^0$ by \eqref{eq:local-quadrature-coercivity}. Write $u_{K,h}=E_K\lambda_K+w$ and define $G_{\lambda_K}:V_{K,h}^0\to(V_{K,h}^0)^*$ by
\[
\ip{G_{\lambda_K}(w)}{v}
=\mathcal A_{K,h}(E_K\lambda_K+w;v)-F_{K,h}(v).
\]
Positive quadrature weights and nodal monotonicity \eqref{eq:quadrature-node-data} imply
\[
\ip{G_{\lambda_K}(w)-G_{\lambda_K}(z)}{w-z}
\ge m\norm{w-z}_{a,h,K}^2.
\]
In particular,
\[
\ip{G_{\lambda_K}(w)}{w}
\ge m\norm{w}_{a,h,K}^2
-\norm{G_{\lambda_K}(0)}_{(V_{K,h}^0)^*}
 \norm{w}_{a,h,K},
\]
where the dual norm is induced by $\norm{\cdot}_{a,h,K}$. The finite-dimensional fixed-point argument of Lemma~\ref{lem:outward-pointing}  gives a zero; preceding local strong monotonicity inequality gives uniqueness. If $V_{K,h}^0=\{0\}$, the prescribed trace already determines the field and the conclusion is immediate.

At the solution, the derivative with respect to $w$ has bilinear form
\[
B_{K,u}(p,v)
=Q_K\!\left[
\bigl(D_\xi A_{Q,h}(x,\nabla u_{K,h})\nabla p\bigr)\cdot\nabla v
\right].
\]
Differentiating the nodal monotonicity inequality along a line gives
$\bigl(D_\xi A_{Q,h}(x,\xi)\zeta\bigr)\cdot\zeta\ge m|\zeta|^2$.
Thus $B_{K,u}(p,p)\ge m\norm{p}_{a,h,K}^2$ on $V_{K,h}^0$. The corresponding square matrix is injective and hence invertible, without requiring symmetry. The finite quadrature sums are $C^1$ functions of the nodal coefficients and $\lambda_K$. The implicit-function theorem gives a local $C^1$ solution map at every trace, and uniqueness makes these local maps agree globally.
\end{proof}

\begin{proposition}[Ideal trace and fine-grid equivalence]
\label{prop:ideal-root-equivalence}
The continuous ideal residual $\Rh:\Lam\to\Lam^*$ has a unique root
$\lambda_h$.  For every $\lambda\in\Lam$, with
$u_\lambda=\Sh(\lambda)$,
\begin{equation}
 \Rh(\lambda)=0
 \quad\Longleftrightarrow\quad
 \mathcal A_h(u_\lambda;v_h)=F_h(v_h)
 \quad\forall v_h\in V_h.
 \label{eq:quadrature-trace-equivalence}
\end{equation}
Consequently, $u_h=\Sh(\lambda_h)$ is the unique solution of the
quadrature-discrete fine-grid problem.
\end{proposition}

\begin{proof}
Using $E_h\mu$ as the lifting in both residuals and applying \eqref{eq:quadrature-lipschitz},
\eqref{eq:reconstruction-lipschitz}, and
$\lVert E_h\mu\rVert_{a,h}=\lVert\mu\rVert_{\Lambda,h}$, we obtain
\begin{equation}
\begin{aligned}
\lVert R_h(\lambda)-R_h(\eta)\rVert_{\Lambda,h,*}
&=
\sup_{\mu\ne0}
\frac{
\left|
\left\langle R_h(\lambda)-R_h(\eta),\mu\right\rangle
\right|
}{
\lVert\mu\rVert_{\Lambda,h}
} \\
&=
\sup_{\mu\ne0}
\frac{
\left|
\mathcal A_h(\Sh(\lambda);E_h\mu)
-
\mathcal A_h(\Sh(\eta);E_h\mu)
\right|
}{
\lVert\mu\rVert_{\Lambda,h}
} \\
&\le
\sup_{\mu\ne0}
\frac{
L\lVert \Sh(\lambda)-\Sh(\eta)\rVert_{a,h}
\lVert E_h\mu\rVert_{a,h}
}{
\lVert\mu\rVert_{\Lambda,h}
} \\
&\le
\frac{L^2}{m}
\lVert\lambda-\eta\rVert_{\Lambda,h}.
\end{aligned}
\label{eq:ideal-residual-lipschitz}
\end{equation}
Thus $R_h$ is Lipschitz continuous, and hence continuous. 

To prove the existence of $\lambda_h$, for $r>\norm{\Rh(0)}_{\Lambda,h,\ast}/m$, strong monotonicity  \eqref{eq:trace-monotonicity}
and trace duality give, for every $\lambda\in\partial B_r(0)$,
\begin{equation}
\begin{aligned}
\ip{\Rh(\lambda)}{\lambda}
&=
\ip{\Rh(\lambda)-\Rh(0)}{\lambda}
+\ip{\Rh(0)}{\lambda} \\
&\ge
m\norm{\lambda}_{\Lambda,h}^{2}
-\norm{\Rh(0)}_{\Lambda,h,\ast}
 \norm{\lambda}_{\Lambda,h} \\
&=
r\left(mr-\norm{\Rh(0)}_{\Lambda,h,\ast}\right)>0.
\end{aligned}
\end{equation}
Since $\Rh$ is continuous, Lemma~\ref{lem:outward-pointing}
therefore yields a root in $B_r(0)$.

For uniqueness, if $\lambda_h$ and $\widetilde{\lambda}_h$ are two
roots, strong monotonicity \eqref{eq:trace-monotonicity} gives
\begin{equation}
m\norm{\lambda_h-\widetilde{\lambda}_h}_{\Lambda,h}^{2}
\le
\ip{\Rh(\lambda_h)-\Rh(\widetilde{\lambda}_h)}
{\lambda_h-\widetilde{\lambda}_h}
=0.
\end{equation}
Since $m>0$, it follows that
$\lambda_h=\widetilde{\lambda}_h$, hence the trace root is unique.

Then to prove \eqref{eq:quadrature-trace-equivalence}, for $v_h\in V_h$, let $\mu$ be its interface trace and choose any lifting
$v_\mu$.  On each subdomain, $v_h-v_\mu$ has zero boundary trace.  The local
finite element equations give
\begin{equation}
\begin{aligned}
\mathcal A_h(u_\lambda;v_h)-F_h(v_h)
&=
\mathcal A_h\bigl(u_\lambda;
v_\mu+(v_h-v_\mu)\bigr)
-F_h\bigl(v_\mu+(v_h-v_\mu)\bigr) \\
&=
\mathcal A_h(u_\lambda;v_\mu)-F_h(v_\mu)
+\mathcal A_h(u_\lambda;v_h-v_\mu)
-F_h(v_h-v_\mu) \\
&=
\mathcal A_h(u_\lambda;v_\mu)-F_h(v_\mu) \\
&=
\ip{\Rh(\lambda)}{\mu}.
\end{aligned}
\label{eq:quadrature-defect-trace-action}
\end{equation}
If $\Rh(\lambda)=0$, this identity gives the global equation in  \eqref{eq:quadrature-trace-equivalence}.  Conversely,
if the global equation holds, take $v_h=v_\mu$ for arbitrary $\mu$. Thus
$\Sh(\lambda_h)$ solves the global problem.  Any global solution satisfies the local equations
under subdomain-interior tests and hence equals $\Sh(\lambda)$ for its
trace $\lambda$.  Equation~\eqref{eq:quadrature-trace-equivalence} and
uniqueness of the trace root $\lambda_h$ then give uniqueness of the global solution $u_h=\Sh(\lambda_h)$.
\end{proof}

Thus the matched ideal method has no approximation term in $H$ relative to
the quadrature-discrete fine-grid solution.

\subsection{Pointwise error quantities and residual control}

We now quantify the effect of replacing the ideal local
maps by learned maps. The local field error and
reconstruction sensitivity control the residual discrepancy,
which combines with the algebraic solve tolerance to
determine the trace error.

\begin{definition}[Pointwise error quantities]
\label{def:errors}
At any trace $\lambda\in\Lam$ where the learned local Dirichlet map is
differentiable, define
the pointwise solution-learning error, residual discrepancy, and sensitivity
by
\begin{align}
 \elearnpt{\lambda}
 &:=
 \norm{\St(\lambda)-\Sh(\lambda)}_{a,h},
 \label{eq:learn-error-pointwise}\\
 \erespt{\lambda}
 &:=
 \norm{\Rt(\lambda)-\Rh(\lambda)}_{\Lambda,h,\ast},
 \label{eq:res-error-pointwise}\\
 \Csenspt{\lambda}
 &:=
 \sup_{\mu\ne0}
 \frac{\norm{D\St(\lambda)[\mu]}_{a,h}}
      {\norm{\mu}_{\Lambda,h}}.
 \label{eq:sensitivity-pointwise}
\end{align}
A returned trace satisfies the \emph{algebraic residual test} at tolerance
$\etas$ if
\begin{equation}
 \norm{\Rt(\lambda_\theta)}_{\Lambda,h,\ast}\le\etas.
 \label{eq:solve-error}
\end{equation}
\end{definition}

\begin{theorem}[Pointwise conditional trace estimate]
\label{thm:trace}
Let $\lambda_h$ be the unique ideal root from
Proposition~\ref{prop:ideal-root-equivalence}.  Let $\lambda_\theta\in\Lam$ be any
differentiability point satisfying \eqref{eq:solve-error}.  Then
\begin{align}
 \norm{\lambda_\theta-\lambda_h}_{\Lambda,h}
 &\le
 \frac{\erespt{\lambda_\theta}+\etas}{m}
 \label{eq:trace-error}\\
 &\le
\frac{L\Csenspt{\lambda_\theta}\elearnpt{\lambda_\theta}
       +\etas}{m}.
 \label{eq:trace-error-learning}
\end{align}
\end{theorem}

\begin{proof}
For any trace $\mu\in\Lambda_{H,h}$, define the learned tangent field as in \eqref{eq:learned-reconstruction-sensitivity}
\begin{equation*}
 z_{\theta,\mu}
 :=
 D\St(\lambda_\theta)[\mu]
 =
 \left.
 \frac{\mathrm d}{\mathrm dt}
 \St(\lambda_\theta+t\mu)
 \right|_{t=0},
 \qquad
 \left.z_{\theta,\mu}\right|_K
 =
 DS_{K,h,\theta}(P_K\lambda_\theta)[P_K\mu].
 \label{eq:learned-tangent-field}
\end{equation*}
Since the learned reconstruction is trace-exact,
$\gamma_{\partial K}(\St(\lambda)|_K)=P_K\lambda$, differentiation gives
\begin{equation}
\begin{aligned}
 \gamma_{\partial K}
 \left(
 D\St(\lambda)[\mu]\big|_K
 \right)
 &=
 \left.\frac{\mathrm d}{\mathrm dt}\right|_{t=0}
 \gamma_{\partial K}
 \left(
 \St(\lambda+t\mu)\big|_K
 \right) \\
 &=
 \left.\frac{\mathrm d}{\mathrm dt}\right|_{t=0}
 P_K(\lambda+t\mu)
 =
 P_K\mu .
\end{aligned}
\label{eq:learned-tangent-trace}
\end{equation}
Thus $z_{\theta,\mu}\in V_h$ is a discrete lifting of $\mu$.
Using this lifting in \eqref{eq:ideal-residual} and
\eqref{eq:variational-residual} gives
\begin{equation}
\label{eq:res}
\begin{aligned}
\ip{\Rh(\lambda_\theta)}{\mu}
&=
\mathcal A_h(\Sh(\lambda_\theta);z_{\theta,\mu})
-F_h(z_{\theta,\mu}),\\
\ip{\Rt(\lambda_\theta)}{\mu}
&=
\mathcal A_h(\St(\lambda_\theta);z_{\theta,\mu})
-F_h(z_{\theta,\mu}).
\end{aligned}
\end{equation}
Subtracting these identities cancels the load terms.
Using \eqref{eq:local-quadrature-form}, we obtain
\begin{equation*}
 \ip{\Rt(\lambda_\theta)-\Rh(\lambda_\theta)}{\mu}
 =
 \sum_{T\in\T_h}Q_T\!\left[
 \bigl(A(x,\nabla\St(\lambda_\theta))
       -A(x,\nabla\Sh(\lambda_\theta))\bigr)
 \cdot\nabla z_{\theta,\mu}
 \right].
\end{equation*}
Lipschitz continuity and Cauchy--Schwarz inequality therefore give
\begin{align*}
\left|
 \left\langle
 R_\theta(\lambda_\theta)-R_h(\lambda_\theta),\mu
 \right\rangle
\right|
&\le
LQ_h\!\left[
 \left|
 \nabla \St(\lambda_\theta)
 -\nabla \Sh(\lambda_\theta)
 \right|
 \left|\nabla z_{\theta,\mu}\right|
\right] \\
&\le
L\left(
 Q_h\!\left[
 \left|
 \nabla \St(\lambda_\theta)
 -\nabla \Sh(\lambda_\theta)
 \right|^2
 \right]
\right)^{1/2}
\left(
 Q_h\!\left[
 \left|\nabla z_{\theta,\mu}\right|^2
 \right]
\right)^{1/2} \\
&=
L\norm{
 \St(\lambda_\theta)-\Sh(\lambda_\theta)
}_{a,h}
\norm{
 D\St(\lambda_\theta)[\mu]
}_{a,h}.
\end{align*}
For $\mu\ne0$, dividing
above inequality by
$\norm{\mu}_{\Lambda,h}$ gives
\begin{align*}
\frac{
 \left|
 \left\langle
 \Rt(\lambda_\theta)-\Rh(\lambda_\theta),\mu
 \right\rangle
 \right|
}{
 \norm{\mu}_{\Lambda,h}
}
&\le
L\elearnpt{\lambda_\theta}
\frac{
 \norm{D\St(\lambda_\theta)[\mu]}_{a,h}
}{
 \norm{\mu}_{\Lambda,h}
} \\
&\le
L\elearnpt{\lambda_\theta}
\Csenspt{\lambda_\theta}.
\end{align*}
Taking the supremum over all nonzero
$\mu\in\Lambda_{H,h}$ yields
\begin{equation}
 \erespt{\lambda_\theta}
 \le
 L\Csenspt{\lambda_\theta}
 \elearnpt{\lambda_\theta}.
 \label{residual bound}
\end{equation}The triangle inequality and \eqref{eq:solve-error} give
\begin{equation*}
 \norm{\Rh(\lambda_\theta)}_{\Lambda,h,\ast}
 \le
 \norm{\Rh(\lambda_\theta)-\Rt(\lambda_\theta)}_{\Lambda,h,\ast}
 +\norm{\Rt(\lambda_\theta)}_{\Lambda,h,\ast}
 \le\erespt{\lambda_\theta}+\etas.
\end{equation*}
Applying \eqref{eq:trace-monotonicity}, $\Rh(\lambda_h)=0$, trace duality,
and the ideal residual bound above gives
\begin{equation}
\begin{aligned}
m\norm{\lambda_\theta-\lambda_h}_{\Lambda,h}^{2}
&\le
\ip{\Rh(\lambda_\theta)-\Rh(\lambda_h)}{\lambda_\theta-\lambda_h} \\
&=
\ip{\Rh(\lambda_\theta)}{\lambda_\theta-\lambda_h} \\
&\le
\norm{\Rh(\lambda_\theta)}_{\Lambda,h,\ast}
\norm{\lambda_\theta-\lambda_h}_{\Lambda,h} \\
&\le
\bigl(\erespt{\lambda_\theta}+\etas\bigr)
\norm{\lambda_\theta-\lambda_h}_{\Lambda,h},
\end{aligned}
\end{equation}
If $\lambda_\theta=\lambda_h$ the result \eqref{eq:trace-error} is trivial, otherwise it follows by dividing by
$m\norm{\lambda_\theta-\lambda_h}_{\Lambda,h}$. Then substitution of the residual bound \eqref{residual bound} gives \eqref{eq:trace-error-learning}.
\end{proof}

At any differentiability point $\lambda$,
$\St(\lambda)=\Sh(\lambda)$ implies
$R_\theta(\lambda)=R_h(\lambda)$, even if
$D\St(\lambda)\ne D\Sh(\lambda)$.
Indeed, the hard trace condition makes
$z_{\theta,\mu}:=D\St(\lambda)[\mu]$
a lifting of $\mu$. By \eqref{eq:res} for every
$\mu\in\Lambda_{H,h}$,
\begin{equation*}
\ip{R_\theta(\lambda)}{\mu}
=
\mathcal A_h(\Sh(\lambda);z_{\theta,\mu})-F_h(z_{\theta,\mu})
=
\ip{R_h(\lambda)}{\mu}.
\end{equation*}

The learned FEM trace residual need not be monotone.  Thus
Theorem~\ref{thm:trace} applies to any returned trace satisfying
\eqref{eq:solve-error}, it assumes neither a learned root nor iteration
convergence.  Condition~\eqref{eq:solve-error} controls only algebraic solve
error, not total error.  The quantity $\etas$ is online-computable.
$\elearnpt{\lambda}$ and $\erespt{\lambda}$ require the ideal local map.

A separate existence result follows if the residual
discrepancy is controlled uniformly near the ideal root.

\begin{corollary}[Existence under uniform residual perturbation]
\label{cor:learned-root-existence}
Let $\overline B_r(\lambda_h)$ be the closed ball of radius $r$ in
$\norm{\cdot}_{\Lambda,h}$, and suppose that $\Rt$ is continuous on this
ball.  If
\begin{equation}
 \sup_{\lambda\in\overline B_r(\lambda_h)}
 \norm{\Rt(\lambda)-\Rh(\lambda)}_{\Lambda,h,\ast}
 \le \varepsilon < mr,
 \label{eq:uniform-residual-perturbation}
\end{equation}
then $\Rt$ has a root $\widehat\lambda_\theta$ in
$\overline B_r(\lambda_h)$, and every such root satisfies
\begin{equation}
 \norm{\widehat\lambda_\theta-\lambda_h}_{\Lambda,h}
 \le \frac{\varepsilon}{m}.
 \label{eq:learned-root-distance}
\end{equation}
\end{corollary}

\begin{proof}
For $\lambda\in\partial B_r(\lambda_h)$, we have
$\norm{\lambda-\lambda_h}_{\Lambda,h}=r$. Since $\Rh(\lambda_h)=0$,
 applying \eqref{eq:trace-monotonicity}, trace duality and
\eqref{eq:uniform-residual-perturbation} gives
\begin{equation}
\begin{aligned}
\ip{\Rt(\lambda)}{\lambda-\lambda_h}
&=
\ip{\Rh(\lambda)-\Rh(\lambda_h)}{\lambda-\lambda_h}
+\ip{\Rt(\lambda)-\Rh(\lambda)}{\lambda-\lambda_h} \\
&\ge
m\norm{\lambda-\lambda_h}_{\Lambda,h}^{2}
-\norm{\Rt(\lambda)-\Rh(\lambda)}_{\Lambda,h,\ast}
 \norm{\lambda-\lambda_h}_{\Lambda,h} \\
&\ge
mr^{2}-\varepsilon r
=
r(mr-\varepsilon)>0.
\end{aligned}
\end{equation}
Then Lemma~\ref{lem:outward-pointing} gives a zero $\widehat\lambda_\theta$ of $\Rt$ in the ball.  At any
such root,
$\norm{\Rh(\widehat\lambda_\theta)}_{\Lambda,h,\ast}\le\varepsilon$.
Since $\Rt(\widehat{\lambda}_\theta)=0$ and
$\Rh(\lambda_h)=0$, ideal monotonicity \eqref{eq:trace-monotonicity}, trace duality, and
\eqref{eq:uniform-residual-perturbation} give
\begin{equation}
\begin{aligned}
m\norm{\widehat\lambda_\theta-\lambda_h}_{\Lambda,h}^{2}
&\le
\ip{\Rh(\widehat{\lambda}_\theta)-\Rh(\lambda_h)}
{\widehat\lambda_\theta-\lambda_h} \\
&=
\ip{\Rh(\widehat{\lambda}_\theta)
-\Rt(\widehat{\lambda}_\theta)}
{\widehat\lambda_\theta-\lambda_h} \\
&\le
\norm{\Rh(\widehat{\lambda}_\theta)
-\Rt(\widehat{\lambda}_\theta)}_{\Lambda,h,\ast}
\norm{\widehat\lambda_\theta-\lambda_h}_{\Lambda,h} \\
&\le
\varepsilon\norm{\widehat\lambda_\theta-\lambda_h}_{\Lambda,h}
\end{aligned}
\end{equation}

If $\widehat\lambda_\theta=\lambda_h$, the bound is immediate. Otherwise,
division by $m\norm{\widehat\lambda_\theta-\lambda_h}_{\Lambda,h}$ proves
\eqref{eq:learned-root-distance}.

\end{proof}

Condition~\eqref{eq:uniform-residual-perturbation} is sufficient for the existence of a learned root. The pointwise estimates below do not require this uniform condition.

\subsection{Quadrature consistency}
The preceding estimates compare the learned and ideal
discrete solutions. Comparison with the continuous solution
also requires control of the consistency errors introduced
by quadrature and discrete data. For a solution $u\in H_0^1(\Omega)\cap C(\overline\Omega)$, let $I_hu\in V_h$ be its nodal $Q_1$ interpolation.
We define the quadrature-consistency functional by
\begin{align}
 \equad(u;h)
 &:=\sup_{w_h\ne 0}
 \frac{\abs{F(w_h)-F_h(w_h)}}{\norm{w_h}_{a,h}}+
 \sup_{w_h\ne 0}
 \frac{\abs{\mathcal A(I_hu;w_h)-
                   \mathcal A_h(I_hu;w_h)}}
      {\norm{w_h}_{a,h}}.
 \label{eq:quadrature-consistency}
\end{align}

\begin{lemma}[Quadrature-discrete FEM error estimate]
\label{lem:nonlinear-strang}
Under the assumptions \eqref{eq:monotone}, \eqref{eq:lipschitz}, \eqref{eq:quadrature-node-data}, and \eqref{eq:quadrature-norm-equivalence}. Let $u\in H_0^1(\Omega)\cap C(\overline\Omega)$ be the solution of \eqref{eq:weak}, so that its nodal interpolant $I_hu$ is well-defined, and let $u_h\in V_h$ satisfy
\begin{equation}
 \mathcal A_h(u_h;v_h)=F_h(v_h)
 \quad\forall v_h\in V_h.
 \label{eq:global-quadrature-fem}
\end{equation}
Then
\begin{equation}
 \norm{u-u_h}_a
 \le
 \left(1+\frac{L}{m c_Q^2}\right)
 \norm{u-I_hu}_a
 +\frac{1}{m c_Q}\equad(u;h).
 \label{eq:nonlinear-strang}
\end{equation}
Consequently, if $u\in H^2(\Omega)$,
\begin{equation}
 \norm{u-u_h}_a
 \le
 C_I\left(1+\frac{L}{m c_Q^2}\right)
 h\abs{u}_{H^2(\Omega)}
 +\frac{1}{m c_Q}\equad(u;h).
 \label{eq:nonlinear-strang-interpolated}
\end{equation}
\end{lemma}

\begin{proof}
Set $e_h=u_h-I_hu$.  Quadrature monotonicity \eqref{eq:quadrature-monotonicity} and
\eqref{eq:global-quadrature-fem} give
\begin{align}
 m\norm{e_h}_{a,h}^2
 &\le
 \mathcal A_h(u_h;e_h)-\mathcal A_h(I_hu;e_h)
 \nonumber\\
 &=F_h(e_h)-\mathcal A_h(I_hu;e_h).
 \label{eq:strang-monotone-step}
\end{align}
Inserting $F(e_h)$, $\mathcal A(u;e_h)$, and
$\mathcal A(I_hu;e_h)$, and using the exact weak equation \eqref{eq:weak},
definition \eqref{eq:quadrature-consistency}, exact-form Lipschitz continuity
and \eqref{eq:quadrature-norm-equivalence}, we obtain
\begin{equation}
\begin{aligned}
m\norm{e_h}_{a,h}^{2}
&\le
\left(F_h(e_h)-F(e_h) \right)
+\left(\mathcal A(u;e_h)-\mathcal A(I_hu;e_h) \right)
+\left(\mathcal A(I_hu;e_h)-\mathcal A_h(I_hu;e_h) \right) \\
&\le
\equad(u;h)\norm{e_h}_{a,h}
+L\norm{u-I_hu}_{a}\norm{e_h}_{a} \\
&\le
\left[
\equad(u;h)
+\frac{L}{c_Q}\norm{u-I_hu}_{a}
\right]\norm{e_h}_{a,h}.
\end{aligned}
\label{eq:quadrature-fem-error}
\end{equation}
If $\norm{e_h}_{a,h}=0$, the desired estimate is immediate.
Otherwise, dividing by $m\norm{e_h}_{a,h}$ yields
\begin{equation}
 \norm{e_h}_{a,h}
 \le\frac{1}{m}\equad(u;h)
 +\frac{L}{m c_Q}\norm{u-I_hu}_a.
\end{equation}
Finally with the triangle inequality and \eqref{eq:quadrature-norm-equivalence},
\begin{align}
 \norm{u-u_h}_a
 \le\norm{u-I_hu}_a+\norm{e_h}_a
 &\le\norm{u-I_hu}_a+\frac{1}{c_Q}\norm{e_h}_{a,h} \nonumber\\
 &\le \left(1+\frac{L}{m c_Q^2}\right)
 \norm{u-I_hu}_a
 +\frac{1}{m c_Q}\equad(u;h).
\end{align}
This proves \eqref{eq:nonlinear-strang}. For $d=2,3$, the additional assumption $u\in H^2(\Omega)$ gives a continuous representative on the rectangular domain and the nodal $Q_1$ interpolation estimate $\norm{u-I_hu}_a\le C_Ih|u|_{H^2(\Omega)}$. Substitution proves \eqref{eq:nonlinear-strang-interpolated}.
\end{proof}

Common quadrature in the two trace residuals does not eliminate
\eqref{eq:quadrature-consistency}.  For mesh convergence, assume
\begin{equation}
 \equad(u;h)\le C_{\rm quad}h^s,
 \qquad s>0,
 \label{eq:quadrature-rate-assumption}
\end{equation}
where $C_{\rm quad}$ is uniform over the mesh sequence.  This is an explicit
consistency assumption, not a consequence of quadrature positivity.
The functional contains the approximation of $(A,f)$ by
$(A_{Q,h},f_{Q,h})$ and the integration error of the quadrature rule.  For
direct point evaluation of smooth data, standard elementwise quadrature
estimates apply when the pullbacks of $f$ and $A(x,\nabla I_hu)$ have
mesh-uniform regularity.  Otherwise the data-approximation error must be
estimated separately.  We require no particular rate beyond
\eqref{eq:quadrature-rate-assumption}; taking $s\ge1$ is sufficient for the quadrature term in this bound to preserve first-order $Q_1$ energy convergence. An assumed upper bound with $s<1$ does not itself rule out faster actual decay.

\subsection{Pointwise error estimate and convergence}

Now we combine the finite element estimate, the trace
perturbation bound, and the local reconstruction error
to estimate the total field error. Set
$u^\theta_{H,h}=\St(\lambda_\theta)$ and
$u_h=\Sh(\lambda_h)$, and collect the resulting
contributions into the following three groups.

\begin{definition}[Three error groups]
\label{def:three-error-groups}
At the returned trace $\lambda_\theta$, we define
\begin{align}
 \EFEM(u;h)
 &:=h\abs{u}_{H^2(\Omega)},
 \label{eq:fem-error-group}\\
 \Eloc(\lambda_\theta)
 &:=\elearnpt{\lambda_\theta},
 \label{eq:local-error-group}\\
 \Eglob(u,h;\lambda_\theta)
 &:=\equad(u;h)+\erespt{\lambda_\theta}+\etas.
 \label{eq:global-error-group}
\end{align}
These are the finite element, local reconstruction, and global residual
groups, respectively.  The residual bound in the proof of
Theorem~\ref{thm:trace} shows that $\Eloc$ and the residual-discrepancy
component of $\Eglob$ are correlated.  The groups organize the bound and they are not an orthogonal error decomposition.
\end{definition}

Here $\Eloc=e_{\mathrm{learn}}$ is a shorter name for the same local map error at the returned trace. The three groups collect the five contributions displayed at the start of this section: $\Eglob$ combines quadrature consistency, trace residual discrepancy, and algebraic error. Only the algebraic residual is checked in the online stopping criterion.

\begin{theorem}[Pointwise conditional error estimate]
\label{thm:main}
Assume $u\in H^2(\Omega)$, the matched $Q_1$ construction, the
discrete quadrature-data condition \eqref{eq:quadrature-node-data}, flux
monotonicity \eqref{eq:monotone}, flux Lipschitz continuity
\eqref{eq:lipschitz}, and the lower quadrature bound in
\eqref{eq:quadrature-norm-equivalence}.  Let $\lambda_h$ be the unique
ideal root from Proposition~\ref{prop:ideal-root-equivalence}, and let
$\lambda_\theta$ be any differentiability point satisfying
\eqref{eq:solve-error}.
Then the error has the three-term bound
\begin{equation}
 \norm{u-u_{H,h}^\theta}_a
 \le
 C_{\rm FEM}\EFEM(u;h)
 +\frac{1}{c_Q}\Eloc(\lambda_\theta)
 +C_{\rm glob}\Eglob(u,h;\lambda_\theta),
 \label{eq:main-bound}
\end{equation}
where
$
 C_{\rm FEM}=C_I\left(1+\frac{L}{m c_Q^2}\right),
 \
 C_{\rm glob}=\max\left\{\frac{1}{m c_Q},
                         \frac{L}{m^2c_Q}\right\}.$
After absorbing mesh-independent constants,
\begin{equation}
 \norm{u-u_{H,h}^\theta}_a
 \le C\left(
 \EFEM(u;h)
 +\Eloc(\lambda_\theta)
 +\Eglob(u,h;\lambda_\theta)\right).
 \label{eq:main-bound-compact}
\end{equation}
\end{theorem}

\begin{proof}
Insert the ideal quadrature-FEM fields at the ideal and computed traces:
\begin{align}
 \norm{u-\St(\lambda_\theta)}_a
 \le{}&
 \norm{u-\Sh(\lambda_h)}_a
 +\norm{\Sh(\lambda_h)-\Sh(\lambda_\theta)}_a
 +\norm{\Sh(\lambda_\theta)-\St(\lambda_\theta)}_a.
 \label{eq:main-triangle}
\end{align}
Lemma~\ref{lem:nonlinear-strang} bounds the first term.  Norm equivalence \eqref{eq:quadrature-norm-equivalence} and
\eqref{eq:learn-error-pointwise} bound the third term by
$c_Q^{-1}\elearnpt{\lambda_\theta}$.  For the middle term,
Lemma~\ref{lem:ideal-stability}, Theorem~\ref{thm:trace}, and norm
equivalence \eqref{eq:quadrature-norm-equivalence} give
\begin{align}
 \norm{\Sh(\lambda_h)-\Sh(\lambda_\theta)}_a
 &\le\frac{1}{c_Q}
 \norm{\Sh(\lambda_h)-\Sh(\lambda_\theta)}_{a,h}
 \nonumber\\
 &\le\frac{L}{mc_Q}
 \norm{\lambda_h-\lambda_\theta}_{\Lambda,h}
 \nonumber\\
 &\le\frac{L}{m^2c_Q}
 \bigl(\erespt{\lambda_\theta}+\etas\bigr).
\end{align}
Combining the three estimates gives the expanded inequality
\begin{align}
 \norm{u-u_{H,h}^\theta}_a
 \le{}&
 C_I\left(1+\frac{L}{m c_Q^2}\right)
 h\abs{u}_{H^2(\Omega)}
 +\frac{1}{m c_Q}\equad(u;h)
 \nonumber\\
 &+\frac{1}{c_Q}\elearnpt{\lambda_\theta}
 +\frac{L}{m^2c_Q}
 \bigl(\erespt{\lambda_\theta}+\etas\bigr).
 \label{eq:main-bound-expanded}
\end{align}
Definition~\ref{def:three-error-groups} and the definition of
$C_{\rm glob}$ prove \eqref{eq:main-bound}.
Equation~\eqref{eq:main-bound-compact} follows by absorbing the
mesh-independent constants.
\end{proof}

We next identify conditions under which the constants in
the error estimate remain uniform across a parameter family.

\begin{corollary}[Parameter family with uniform constants]
\label{cor:parameter-uniform}
Let $\rho\in\mathcal P$.  Suppose that the hypotheses of
Theorem~\ref{thm:main} hold for $(A_\rho,f_\rho)$ and that
\begin{equation*}
 m_\rho\ge m_*>0,
 \qquad L_\rho\le L^*<\infty.
\end{equation*}
Let the mesh and quadrature rule be fixed over $\mathcal P$, with constants
$c_Q>0$ and $C_I$.
Write $\EFEM^\rho$, $\Eloc^\rho$, and $\Eglob^\rho$ for the three groups at
parameter $\rho$.  Every returned trace satisfying the parameterwise
algebraic residual test obeys
\begin{equation}
 \norm{u_\rho-u_{H,h}^{\theta,\rho}}_a
 \le
 C_{\rm FEM}^*\EFEM^\rho
 +\frac{1}{c_Q}\Eloc^\rho
 +C_{\rm glob}^*\Eglob^\rho,
 \label{eq:parameter-uniform-bound}
\end{equation}
where
$
 C_{\rm FEM}^*=C_I\left(1+\frac{L^*}{m_*c_Q^2}\right),
 \
 C_{\rm glob}^*=\max\left\{\frac{1}{m_*c_Q},
                   \frac{L^*}{m_*^2c_Q}\right\}.
$
\end{corollary}

\begin{proof}
Apply Theorem~\ref{thm:main} for each fixed $\rho$. Replacing $m_\rho$ by its uniform lower bound $m_\ast$ and $L_\rho$ by its uniform upper bound $L^\ast$ bounds each coefficient by the corresponding constant stated above.
\end{proof}

The constants are uniform, but the error need not be.  A uniform field bound
also requires uniform control of $|u_\rho|_{H^2(\Omega)}$,
$\mathcal E_{\mathrm{loc}}^\rho$, and
$\mathcal E_{\mathrm{glob}}^\rho$ over $\mathcal P$. For convergence along a mesh sequence, we additionally track the decay of the error groups under uniform stability constants.

\begin{corollary}[Mesh-indexed convergence from pointwise estimates]
\label{cor:convergence}
Let $h_\ell\to0$. Suppose that the hypotheses of Theorem~\ref{thm:main} hold at every level, with uniform
shape regularity and constants satisfying
$m_\ell\ge m_*>0$, $L_\ell\le L^*$, $c_{Q,\ell}\ge c_*>0$, and $C_{I,\ell}\le C_I^*$.
Let $\lambda_{h,\ell}$ be the unique ideal root and let
$\lambda_{\theta,\ell}$ be a differentiability point satisfying
\begin{equation}
 \norm{R_{\theta,\ell}(\lambda_{\theta,\ell})}
       _{\Lambda,h_\ell,\ast}
 \le \eta_{\mathrm{solve},\ell}.
 \label{eq:mesh-solve-certificate}
\end{equation}
Define the level-dependent groups by
\begin{equation*}
 \mathcal E_{\mathrm{loc},\ell}:=\Eloc(\lambda_{\theta,\ell}),
 \qquad
 \mathcal E_{\mathrm{glob},\ell}:=
 \varepsilon_{\mathrm{quad},\ell}
 +e_{\mathrm{res},\ell}(\lambda_{\theta,\ell})
 +\eta_{\mathrm{solve},\ell}.
\end{equation*}
If, for some $q_{\rm loc},q_{\rm glob}>0$,
\begin{align}
 \mathcal E_{\mathrm{loc},\ell}
 &\le C_{\rm loc}h_\ell^{q_{\rm loc}},
 \label{eq:local-rate-assumption}\\
 \mathcal E_{\mathrm{glob},\ell}
 &\le C_{\mathrm{glob}}^{\mathrm{rate}}h_\ell^{q_{\rm glob}},
 \label{eq:global-rate-assumption}
\end{align}
then
\begin{equation}
 \norm{u-u_{H_\ell,h_\ell}^{\theta_\ell}}_a
 \le C h_\ell^{\min\{1,q_{\rm loc},q_{\rm glob}\}},
 \label{eq:three-group-convergence-rate}
\end{equation}
where $C$ is independent of $\ell$.  In particular,
$q_{\rm loc}\ge1$ and $q_{\rm glob}\ge1$ preserve the first-order $Q_1$
energy rate.  If $C_{\mathrm{sens},\ell}$ is uniformly bounded, the
residual bound from Theorem~\ref{thm:trace} transfers the decay of
$\mathcal E_{\mathrm{loc},\ell}$ to the residual-discrepancy component of
$\mathcal E_{\mathrm{glob},\ell}$.  Quadrature and algebraic errors must
still satisfy \eqref{eq:global-rate-assumption}.
\end{corollary}

\begin{proof}

By hypothesis and the coefficient comparison used in
Corollary~\ref{cor:parameter-uniform}, there exist positive constants independent of $\ell$
such that
\begin{equation}
 m_\ell\ge m_\ast,\qquad
 L_\ell\le L^\ast,\qquad
 c_{Q,\ell}\ge c_\ast,\qquad
 C_{I,\ell}\le C_I^\ast,
\end{equation}
and the coefficients in Theorem~\ref{thm:main} are uniformly bounded by
$\overline C_{\mathrm{FEM}}$, $c_\ast^{-1}$, and
$\overline C_{\mathrm{glob}}$.

Applying Theorem~\ref{thm:main} at level $\ell$ and using
\eqref{eq:local-rate-assumption} and
\eqref{eq:global-rate-assumption} gives
\begin{equation*}
 \norm{u-u_{H_\ell,h_\ell}^{\theta_\ell}}_a
 \le C_1h_\ell+C_2h_\ell^{q_{\rm loc}}
      +C_3h_\ell^{q_{\rm glob}},
\end{equation*}
where
$
 C_1=\overline{C}_{\mathrm{FEM}}\,|u|_{H^2(\Omega)},
 \ C_2=c_\ast^{-1}C_{\mathrm{loc}},
 \
 C_3=\overline{C}_{\mathrm{glob}}C_{\mathrm{glob}}^{\mathrm{rate}}
$ are all independent of $\ell$.

Let
$
q=\min\{1,q_{\mathrm{loc}},q_{\mathrm{glob}}\}.
$
For $0<h_\ell\le1$,
\begin{equation}
 C_1h_\ell
 +C_2h_\ell^{q_{\mathrm{loc}}}
 +C_3h_\ell^{q_{\mathrm{glob}}}
 \le
 (C_1+C_2+C_3)h_\ell^q.
\end{equation}
Since $h_\ell\to0$, enlarging the constant to cover the finitely
many preceding levels proves the claim. If
$q_{\mathrm{loc}},q_{\mathrm{glob}}\ge1$, then $q=1$, giving the first-order estimate.

Finally, suppose that
$C_{\mathrm{sens},\ell}(\lambda_{\theta,\ell})
 \le C_{\mathrm{sens}}^\ast$ uniformly. Then
Theorem~\ref{thm:trace}, $L_\ell\le L^\ast$, and the local rate give
\begin{equation}
\begin{aligned}
e_{\mathrm{res},\ell}(\lambda_{\theta,\ell})
&\le
L_\ell C_{\mathrm{sens},\ell}(\lambda_{\theta,\ell})
e_{\mathrm{learn},\ell}(\lambda_{\theta,\ell}) \\
&\le
L^\ast C_{\mathrm{sens}}^\ast
\mathcal E_{\mathrm{loc},\ell}
\le
L^\ast C_{\mathrm{sens}}^\ast C_{\mathrm{loc}}
h_\ell^{q_{\mathrm{loc}}}.
\end{aligned}
\end{equation}
Thus the residual-discrepancy component inherits the local rate.
Since $\mathcal E_{\mathrm{glob},\ell}$ also contains
$\varepsilon_{\mathrm{quad},\ell}$ and
$\eta_{\mathrm{solve},\ell}$, these terms must still satisfy
\eqref{eq:global-rate-assumption}.

\end{proof}

\section{LMSC solution algorithm}
\label{sec:algorithm}

The offline stage constructs the local Dirichlet maps from local finite
element data. Their parameters remain fixed throughout each online solve.
Only the free global trace coefficients are updated.

Let $P_f$ restrict a global trace vector to its $N_f$ free entries.
Write $\lambda(x)=\lambda_D+P_f^Tx$, where $\lambda_D$ contains the
prescribed exterior values and is zero at the free entries.
The online problem is
\begin{equation}
  r(x):=P_f\Rt(\lambda_D+P_f^Tx)=0.
  \label{eq:free-trace-system}
\end{equation}
For nonzero exterior data, the admissible trace space is affine and trace variations have zero exterior values. At the continuous level, a lifting $G\in H^1(\Omega)$ of the prescribed boundary data gives $u=G+w$ with $w\in H_0^1(\Omega)$. 
The shifted flux $A_G(x,\xi)=A(x,\nabla G+\xi)$ retains the monotonicity and Lipschitz constants of $A$. The discrete extension and the boundary-approximation requirement are given in Remark~\ref{rem:inhomogeneous-discrete}.

\begin{remark}[Nonzero boundary data and discrete approximation]
\label{rem:inhomogeneous-discrete}
Let $g$ be the prescribed continuous boundary data and $g_h$ a boundary trace representable on the fine mesh. Define the unconstrained conforming finite element space by
\[
 \widetilde V_h
 =
 \left\{
 v_h\in H^1(\Omega):
 v_h|_K\in V_{K,h}
 \quad\forall K\in\mathcal T_H
 \right\}.
\]
For prescribed discrete boundary data \(g_h\), set
\[
 \widetilde V_h(g_h) =
 \left\{ v_h\in\widetilde V_h: v_h|_{\partial\Omega}=g_h \right\}, \qquad
 \Lambda(g_h):=\lambda_D+\Lam.
\]
In particular,
\(
 V_h=\widetilde V_h(0)
     =\widetilde V_h\cap H_0^1(\Omega).
\)
Extend the discrete forms to \(\widetilde V_h\) using the same local formulas. The exact and learned reconstructions map $\Lambda(g_h)$ into $\widetilde V_h(g_h)$, while their derivatives in admissible directions map $\Lam$ into $V_h$. The ideal FEM equations are tested with $V_h$, and the trace residuals act on $\Lam$. All field differences used in the trace-stability and perturbation proofs have zero exterior trace. Consequently those proofs and their constants remain valid on this affine space.
For comparison with the continuous solution $u$ with boundary data $g$, choose any $v_h\in \widetilde V_h(g_h)$ and define
\[
\varepsilon_{\mathrm{quad}}(v_h;h)
=\sup_{0\ne w_h\in V_h}\frac{|F(w_h)-F_h(w_h)|}{\norm{w_h}_{a,h}}+\sup_{0\ne w_h\in V_h}\frac{|\mathcal A(v_h;w_h)-\mathcal A_h(v_h;w_h)|}{\norm{w_h}_{a,h}}.
\]
The argument of Lemma~\ref{lem:nonlinear-strang}, with $e_h=u_h-v_h\in V_h$, gives
\[
\norm{u-u_h}_a \le\left(1+\frac{L}{mc_Q^2}\right)\norm{u-v_h}_a
+\frac{\varepsilon_{\mathrm{quad}}(v_h;h)}{mc_Q}.
\]
Combining this with the same trace perturbation argument yields
\[
\begin{split}
\norm{u-u_{H,h}^\theta}_a\le{}&
\left(1+\frac{L}{mc_Q^2}\right)\norm{u-v_h}_a+\frac{\varepsilon_{\mathrm{quad}}(v_h;h)}{mc_Q}\\
&+\frac{e_{\mathrm{learn}}(\lambda_\theta)}{c_Q}+\frac{L}{m^2c_Q}\bigl(e_{\mathrm{res}}(\lambda_\theta)+\etas\bigr).
\end{split}
\]
If $u\in H^2(\Omega)$ and $g_h=(I_hu)|_{\partial\Omega}$, choose $v_h=I_hu$ to recover the first-order approximation term in Theorem~\ref{thm:main}. For a different boundary approximation, its effect is included in $\norm{u-v_h}_a$ and must be controlled. An arbitrary $H^1$ continuous lifting alone does not establish the $H^2$ regularity or boundary approximation needed for that rate.
\end{remark}

At each iteration, the learned local maps provide the nodal fields
\(U_{\theta,K}(P_K\lambda)\). The local FEM residuals and their
pullbacks are assembled as in \eqref{eq:defect-jacobian}--\eqref{eq:global-trace-residual}, and the products
\(J_{\theta,K}^{T}q_{\theta,K}\) can be evaluated without explicitly
forming the local Jacobian matrices. This assembly does not require
a potential. If the learned local maps are \(C^2\) in their trace
arguments and the discrete flux satisfies
\begin{equation}
 A_{Q,h}(y,\xi)=\nabla_\xi\Phi_{Q,h}(y,\xi),
 \qquad \Phi_{Q,h}(y,\cdot)\in C^2(\mathbb R^d),
 \qquad y\in\mathcal X_{Q,h},
 \label{eq:potential-flux}
\end{equation}
then the free-trace residual \(r\) is the gradient of the reduced energy
\begin{equation*}
  e_{\theta,h}(x) =\sum_K Q_K\!\left[\Phi_{Q,h}(\cdot,\nabla\St(\lambda(x)))-f\St(\lambda(x))\right].
\end{equation*}
For $z\in\R^{N_f}$, the chain rule and \eqref{eq:variational-residual} give
\begin{equation}
  De_{\theta,h}(x)[z]=\ip{\Rt(\lambda(x))}{P_f^Tz}=z^Tr(x).\label{eq:potential-trace-variation}
\end{equation}
Thus $r=\nabla e_{\theta,h}$ and $Dr=D^2e_{\theta,h}$ is symmetric, but need not be positive definite.

We solve \eqref{eq:free-trace-system} by a damped quasi-Newton iteration,
\begin{equation}
  B_kp^k=-r(x^k), \qquad x^{k+1}=x^k+\alpha_kp^k. \label{eq:trace-update}
\end{equation}

Here \(B_k\) approximates \(Dr(x^k)\). The inverse approximation is initialized from a regularized reference tangent and updated by inverse-BFGS. Local automatic differentiation forms the reference tangent. For potential problems, it is symmetrized
before regularization and factorization. The factorization is reused for a fixed model, mesh, and operator, while the inverse-BFGS history is reset for each query. Nonfinite update pairs and pairs with nonpositive or numerically negligible curvature are discarded. The residual and local pullbacks are evaluated at the current trace.
Backtracking selects $\alpha_k\in(0,1]$ such that $\norm{r(x^{k+1})}_2<\norm{r(x^k)}_2$. The prescribed exterior values remain fixed.

To evaluate the residual in the trace dual norm used by the analysis, let $G_f$ be the Gram matrix of the trace norm defined in Section~\ref{sec:theory}, restricted to the free coefficients. Then
\begin{equation}
  \norm{P_f^Tz}_{\Lambda,h}^2=z^TG_fz, \qquad \eta_k=\left(r(x^k)^TG_f^{-1}r(x^k)\right)^{1/2}. \label{eq:free-energy-dual-norm}
\end{equation}
A trace is accepted only when both conditions hold:
\begin{equation}
\begin{aligned}
  \norm{r(x^k)}_2 &\le \max\{\tau_{\rm abs}, \tau_{\rm rel}\norm{r(x^0)}_2\},\\
  \eta_k &\le \max\{\tau_{\rm abs},\tau_{\rm rel}\eta_0\}.
\end{aligned}
\label{eq:stopping-tests}
\end{equation}
At the accepted trace, $\etas=\eta_k$ supplies the algebraic residual in \eqref{eq:solve-error}. If an attempt fails, the solver refreshes the reference tangent in double precision and retries. A damped Newton iteration with current double-precision tangents is the final recovery step.
Recovery attempts start from the latest iterate and retain the original initial residuals in \eqref{eq:stopping-tests}.

Algorithm~\ref{alg:ldfem} summarizes the offline construction and online
solution.

\noindent\begin{minipage}{\textwidth}
\refstepcounter{tracealgorithm}\label{alg:ldfem}
\hrule
\vspace{0.25em}
\noindent\textbf{Algorithm \thetracealgorithm}\quad
LMSC construction and solution.
\vspace{0.25em}
\hrule
\vspace{0.35em}
\begingroup
\small
\setlength{\tabcolsep}{3pt}
\begin{tabular}{@{}>{\bfseries}p{0.10\linewidth}p{0.84\linewidth}@{}}
Data: &
Local training data, exterior trace $\lambda_D$, initial free vector
$x^0$, tolerances $\tau_{\rm abs}$ and $\tau_{\rm rel}$, and
per-attempt iteration limit $k_{\max}$.\\
Result: &
Computed trace $\lambda_\theta$ and conforming field
$u_{H,h}^{\theta}$, or \textnormal{failure}.\\
\end{tabular}
\vspace{0.2em}

\begin{tabular}{@{}r@{\hspace{0.75em}}>{\raggedright\arraybackslash}p{0.91\linewidth}@{}}
1 & \textbf{Offline:} Generate local FEM solutions, train the
trace-preserving maps, and fix $\theta$.\\
2 & \textbf{Online: for} $k=0,\ldots,k_{\max}$ \textbf{do}\\
3 & \algindentone Set $\lambda^k=\lambda_D+P_f^Tx^k$.
For each $K$, evaluate $\lambda_K^k=P_K\lambda^k$ and
$U_{\theta,K}(\lambda_K^k)$.\\
4 & \algindentone Compute $q_{\theta,K}(\lambda_K^k)$ and assemble
$r^k=P_f\sum_KP_K^T
J_{\theta,K}(\lambda_K^k)^Tq_{\theta,K}(\lambda_K^k)$.\\
5 & \algindentone \textbf{if} \eqref{eq:stopping-tests} holds
\textbf{then return}
$\lambda_\theta=\lambda^k$ and
$u_{H,h}^{\theta}=\St(\lambda_\theta)$.\\
6 & \algindentone \textbf{if} $k=k_{\max}$, or the Euclidean
test holds but the energy-dual test fails,
\textbf{then break}.\\
7 & \algindentone Compute a damped update
\eqref{eq:trace-update}.
If no residual-decreasing step is obtained after the prescribed
retries, \textbf{break}.\\
8 & \textbf{end for}\\
9 & \leavevmode Apply the recovery attempts described above.
Return $\lambda_\theta$ and $\St(\lambda_\theta)$
only if \eqref{eq:stopping-tests} holds.
Otherwise \textbf{return failure}.\\
\end{tabular}
\endgroup
\vspace{0.25em}
\hrule
\end{minipage}

\section{Numerical experiments}
\label{sec:experiments}

The following experiments address five questions: how closely LMSC reproduces fine-grid FEM accuracy; how refinement and training affect the error; whether the trace perturbation estimate describes the measured errors; how the interface equation affects accuracy; and when a trained map can be reused. Online timings are reported separately from accuracy comparisons. Refinement tests use a newly trained map on each mesh, and timing comparisons match discretizations rather than solution errors.

\subsection{Problems, discretization, and evaluation}
\label{sec:test-problems}

We consider three nonlinear elliptic problems on
$\Omega=(0,1)^2$.  Unless stated otherwise, the boundary condition is
homogeneous Dirichlet.  Set $s=\abs{\xi}^2$ and $c=4$.
All numerical tests use potential fluxes. 

\paragraph{Problem I: manufactured solution.}
The first flux has decreasing diffusivity,
\begin{equation}
 A_-(\xi)=\left(1+\frac{c}{1+\abs{\xi}^2}\right)\xi.
 \label{eq:decreasing-kappa}
\end{equation}
Its tangential and radial Jacobian eigenvalues are
$1+c/(1+s)$ and $1+c(1-s)/(1+s)^2$, respectively.  Thus
$m=1-c/8=1/2$ and $L=1+c=5$.  We prescribe
\begin{equation*}
 u_\star(x,y)=\sin(\pi x)\sin(\pi y),
 \qquad
 f_-=-\nabla\cdot A_-(\nabla u_\star).
\end{equation*}

\paragraph{Problem II: localized bipolar source.}
The second flux has increasing, saturating diffusivity,
\begin{equation}
 A_+(\xi)=
 \left(1+\frac{c\abs{\xi}^2}{1+\abs{\xi}^2}\right)\xi,
 \label{eq:increasing-kappa}
\end{equation}
Its tangential and radial Jacobian eigenvalues are $1+cs/(1+s)$ and $1+cs(s+3)/(1+s)^2$, respectively. For $c\ge0$, the radial increment attains its maximum $9c/8$ at $s=3$, so $m=1$ and $L=1+9c/8=5.5$ at $c=4$. The source is
\begin{align}
 f_+(x,y)={}&
 100\exp\{-100[(x-0.30)^2+(y-0.70)^2]\}
 \nonumber\\
 &-
 80\exp\{-100[(x-0.70)^2+(y-0.30)^2]\}.
 \label{eq:bipolar-force}
\end{align}
This problem has no manufactured solution.

\paragraph{Problem III: regularized minimal-surface equation.}
The third flux is
\begin{equation}
 A_{\rm ms}(\xi)
 =\left(\epsilon+\frac{1}{\sqrt{1+\abs{\xi}^2}}\right)\xi,
 \qquad \epsilon=0.1,
 \label{eq:minimal-surface-flux}
\end{equation}
Its tangential and radial Jacobian eigenvalues are $\epsilon+(1+s)^{-1/2}$ and $\epsilon+(1+s)^{-3/2}$. Hence $m=\epsilon=0.1$ and $L=\epsilon+1=1.1$. We prescribe
\begin{align}
 f_{\rm ms}(x,y)={}&
 50\exp\{-100[(x-0.30)^2+(y-0.70)^2]\}
 \nonumber\\
 &-40\exp\{-100[(x-0.70)^2+(y-0.30)^2]\}
 +10\sin(4\pi x)\sin(3\pi y),
 \label{eq:minimal-surface-force}\\
 g_{\rm ms}(x,y)={}&0.2x+0.1\sin(2\pi y)
 \quad\text{on }\partial\Omega.
 \label{eq:minimal-surface-boundary}
\end{align}
This problem has neither a manufactured solution nor homogeneous boundary
data.

All three fluxes satisfy \eqref{eq:potential-flux}, with corresponding continuous potentials  
\begin{equation}
 \begin{aligned}
 \Phi_-(\xi)&=\frac12s+\frac c2\log(1+s),
 &\Phi_+(\xi)&=\frac{1+c}{2}s-\frac c2\log(1+s),\\
 \Phi_{\rm ms}(\xi)&=\frac{\epsilon}{2}s+\sqrt{1+s}-1.
 \end{aligned}
 \label{eq:experimental-potentials}
\end{equation}
For each problem, the discrete potential $\Phi_{Q,h}$ is obtained by evaluating the corresponding continuous potential at the quadrature nodes.

Problem I permits exact error evaluation. Problems II and III use FEM500 references. Problem III also tests nonhomogeneous boundary data.

\paragraph{Discretizations, references, and error norms.}

For an $M\times M$ partition, $H=1/M$, $n=H/h$, and
$K_{\rm edge}=n+1$. The total and free trace counts are
\begin{align}
  N_\Lambda^{\rm total}
  &=(M+1)^2+2M(M+1)(K_{\rm edge}-2),\\
  N_\Lambda^{\rm free}
  &=N_\Lambda^{\rm total}-4M(K_{\rm edge}-1).
  \label{eq:trace-counts}
\end{align}
The free count excludes prescribed exterior nodes.
Table~\ref{tab:setup} gives the baseline meshes and quadrature rules.
FEM$N$ denotes global $Q_1$ FEM on $N\times N$ cells.
The data $A$ and $f$ are evaluated directly at Gauss nodes.
The rules integrate the $Q_1$ gradient seminorm exactly, so $c_Q=1$.
Unless labeled continuous-evaluator, errors use the conforming
reconstruction \eqref{eq:nodal-reconstruction} and common quadrature.

Each mesh and coefficient uses a separately trained map,
except for the coefficient-conditioned family in Section~\ref{sec:reuse}.
Quadrature, stopping-point, and boundary-data tests freeze the baseline map.
All \methodname{} tests use the solver in Section~\ref{sec:algorithm}, with
$\tau_{\rm abs}=10^{-10}$ and $\tau_{\rm rel}=10^{-9}$.

\begin{table}[!ht]
\centering
\caption{Baseline finite element and trace discretization.}
\label{tab:setup}
\begin{tabular}{@{}ll@{}}
\toprule
Quantity & Value\\
\midrule
Subdomain partition & $10\times10$, $H=0.1$\\
Local finite element mesh & $10\times10$ cells, $h=0.01$\\
Trace nodes per edge & $K_{\rm edge}=11$\\
Online trace entries / free trace unknowns & $2101/1701$\\
Reconstructed $Q_1$ field nodes & $10201$ ($2101$ trace, $8100$ decoded interior)\\
Global initialization & coarse $Q_1$ trace, mesh size $1/10$\\
Residual quadrature & \shortstack[l]{Tensor Gauss rule, three points per direction (I, II)\\
Four points per direction (III)}\\
Theorem-aligned error quadrature & $100\times100$ cells; four points per direction\\
Supplementary error quadrature & $240\times240$ cells; four points per direction\\
\bottomrule
\end{tabular}
\end{table}

\paragraph{Local model and training.}
We use the branch--trunk representation
\begin{equation}
  \mathcal N_{\theta,K}(\rho,\lambda_K,\widehat x) =\frac{\sigma}{\sqrt p} B_\theta(\lambda_K)\cdot T_\theta(\widehat x,g_K,\rho), \qquad g_K=(x_{K,c},H),
  \label{eq:supp-neural-correction}
\end{equation}
where $x_{K,c}$ is the subdomain center, both networks have $p=256$ outputs, and $\sigma$ is determined from local data. Parameters are shared across subdomains, and fixed-physics maps omit $\rho$.

At $K_{\rm edge}=11$, the branch takes 40 counterclockwise boundary values and uses five circular-convolution layers with kernel size 3, 96 channels, and $\tanh$ activation, followed by a 256-unit dense layer and the output layer. The trunk has five hidden layers of width 384. The baseline network has 1,852,672 parameters.

For Problem I, we sample $\lambda_K=\lambda_{K,\mathrm{coarse}}+a\zeta_K$, where $\lambda_{K,\mathrm{coarse}}$ contains the coarse FEM solution values at the local boundary nodes, $\zeta_K$ is a zero-mean Gaussian boundary field of length scale 2, and $a$ is log-uniform on $[0.002,0.3]$. Each subdomain has 4096 training and 256 test traces, with $11\times11$ local FEM nodal labels. Training uses Adam for 100,000 updates, batch size 512, a cosine learning rate from $7\times10^{-4}$ to $7\times10^{-6}$, unit gradient clipping, and seed zero. The resulting scale is $\sigma=4.038\times10^{-3}$.

\paragraph{Problem I results.}

In Table~\ref{tab:baseline}, \textit{State/free} counts online algebraic coefficients. \textit{Field grid} records the reconstructed resolution.

\begin{table}[!ht]
\centering
\caption{Manufactured problem: common-quadrature errors for the conforming
\methodname{} reconstruction and classical $Q_1$ fields.}
\label{tab:baseline}
\begin{tabular}{@{}lrrcc@{}}
\toprule
Method & State/free & Field grid & $L^2$ error & $H^1$-seminorm error\\
\midrule
$Q_1$, $h=1/40$ & $1681/1521$ & $40\times40$ & $4.723\times10^{-4}$ & $5.013\times10^{-2}$\\
$Q_1$, $h=1/45$ & $2116/1936$ & $45\times45$ & $3.723\times10^{-4}$ & $4.484\times10^{-2}$\\
$Q_1$, $h=1/50$ & $2601/2401$ & $50\times50$ & $3.017\times10^{-4}$ & $4.030\times10^{-2}$\\
\shortstack[l]{ \methodname{}}
& $2101/1701$ & $100\times100$ & $1.013\times10^{-4}$ & $2.161\times10^{-2}$\\
$Q_1$, $h=1/100$ & $10201/9801$ & $100\times100$ & $7.543\times10^{-5}$ & $2.015\times10^{-2}$\\
\bottomrule
\end{tabular}
\end{table}

\methodname{} retains near-FEM100 gradient accuracy with only $17.4\%$ of its globally coupled free unknowns: the $H^1$-seminorm error is $7.3\%$ larger.

\begin{figure}[!htb]
\centering
\safegraphics[width=0.96\linewidth]{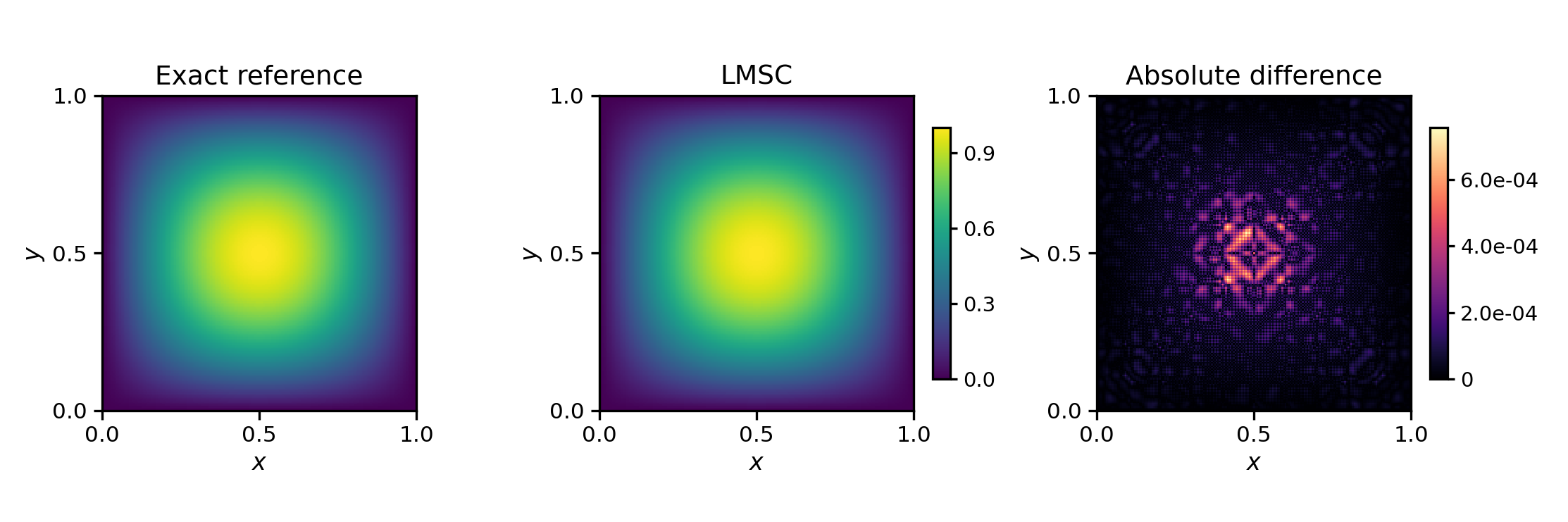}
\caption{Problem I at the baseline resolution: exact reference, \methodname{}
reconstruction, and pointwise absolute difference.}
\label{fig:problem1-fields-convergence}
\end{figure}

\paragraph{Problem II results.}
Problem II uses a separately trained map.  Errors are measured against a $Q_1$ reference with $h=1/500$.

\begin{table}[!htb]
\centering
\caption{Problem II errors relative to the $h=1/500$ reference.}
\label{tab:problem2-main}
\small
\begin{tabular}{@{}lrcc@{}}
\toprule
Method & State/free & $L^2$ error & $H^1$-seminorm error\\
\midrule
$Q_1$, $h=1/10$  & $121/81$      & $3.100\times10^{-3}$ & $1.286\times10^{-1}$\\
$Q_1$, $h=1/20$  & $441/361$     & $8.301\times10^{-4}$ & $6.888\times10^{-2}$\\
$Q_1$, $h=1/50$  & $2601/2401$   & $1.357\times10^{-4}$ & $2.830\times10^{-2}$\\
\methodname{} & $2101/1701$ & $6.510\times10^{-5}$ & $1.547\times10^{-2}$\\
$Q_1$, $h=1/100$ & $10201/9801$  & $3.293\times10^{-5}$ & $1.411\times10^{-2}$\\
$Q_1$, $h=1/250$ & $63001/62001$ & $3.788\times10^{-6}$ & $4.941\times10^{-3}$\\
\bottomrule
\end{tabular}
\end{table}

\begin{figure}[!htb]
\centering
\safegraphics[width=0.96\linewidth]{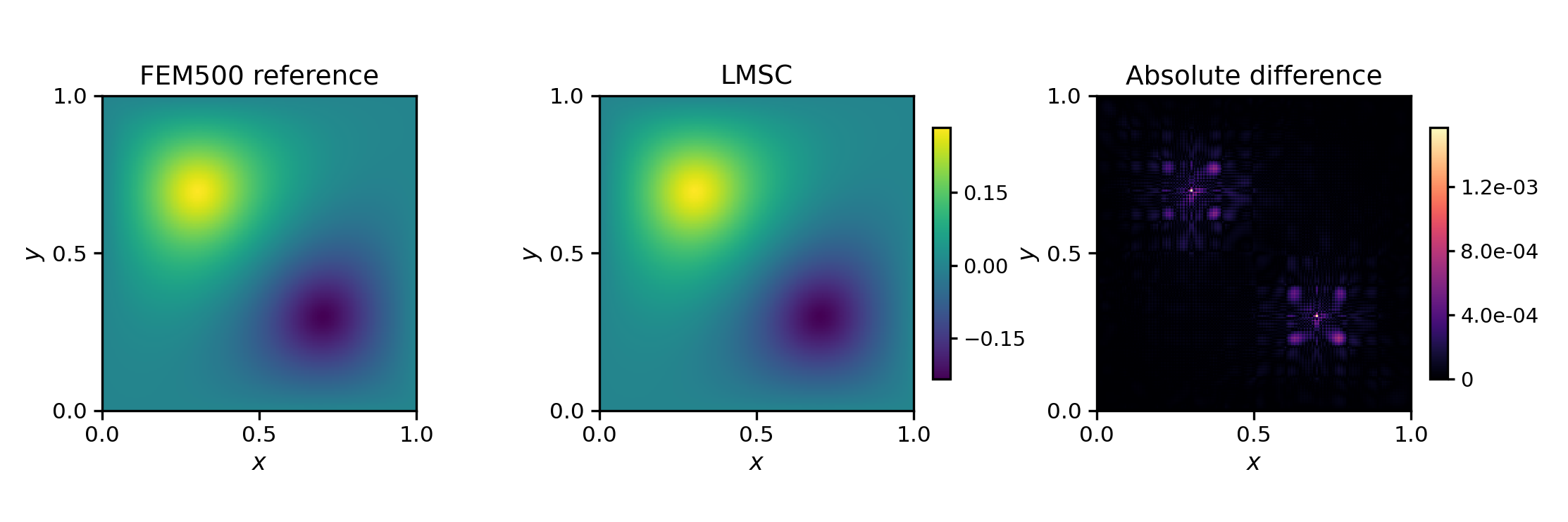}
\caption{Problem II: FEM500 reference, \methodname{} field, and pointwise absolute
difference.}
\label{fig:problem2-main}
\end{figure}

\methodname{} captures the two localized lobes in Figure~\ref{fig:problem2-main},
with an $H^1$-seminorm error $45.3\%$ below FEM50
and $9.6\%$ above FEM100.

The solver takes 12 quasi-Newton updates and reaches Euclidean residual $3.44\times10^{-11}$ and energy-dual residual $2.15\times10^{-11}$. 
\methodname{} uses 17.4\% of the FEM100 free unknowns.

\paragraph{Problem III results.}
Problem III uses a separately trained map and tensor-product Gauss residual quadrature with four points per coordinate direction.  Errors are measured against a $Q_1$ FEM500 reference.

\begin{table}[!htb]
\centering
\caption{Problem III errors relative to the $h=1/500$ reference.}
\label{tab:problem3-main}
\small
\begin{tabular}{@{}lrcc@{}}
\toprule
Method & State/free & $L^2$ error & $H^1$-seminorm error\\
\midrule
$Q_1$, $h=1/10$  & $121/81$      & $3.136\times10^{-2}$ & $7.137\times10^{-1}$\\
$Q_1$, $h=1/20$  & $441/361$     & $7.670\times10^{-3}$ & $3.320\times10^{-1}$\\
$Q_1$, $h=1/50$  & $2601/2401$   & $1.240\times10^{-3}$ & $1.330\times10^{-1}$\\
\methodname{} & $2101/1701$ & $9.496\times10^{-4}$ & $8.946\times10^{-2}$\\
$Q_1$, $h=1/100$ & $10201/9801$  & $2.996\times10^{-4}$ & $6.602\times10^{-2}$\\
$Q_1$, $h=1/250$ & $63001/62001$ & $3.695\times10^{-5}$ & $2.309\times10^{-2}$\\
\bottomrule
\end{tabular}
\end{table}

\begin{figure}[!htb]
\centering
\safegraphics[width=0.96\linewidth]{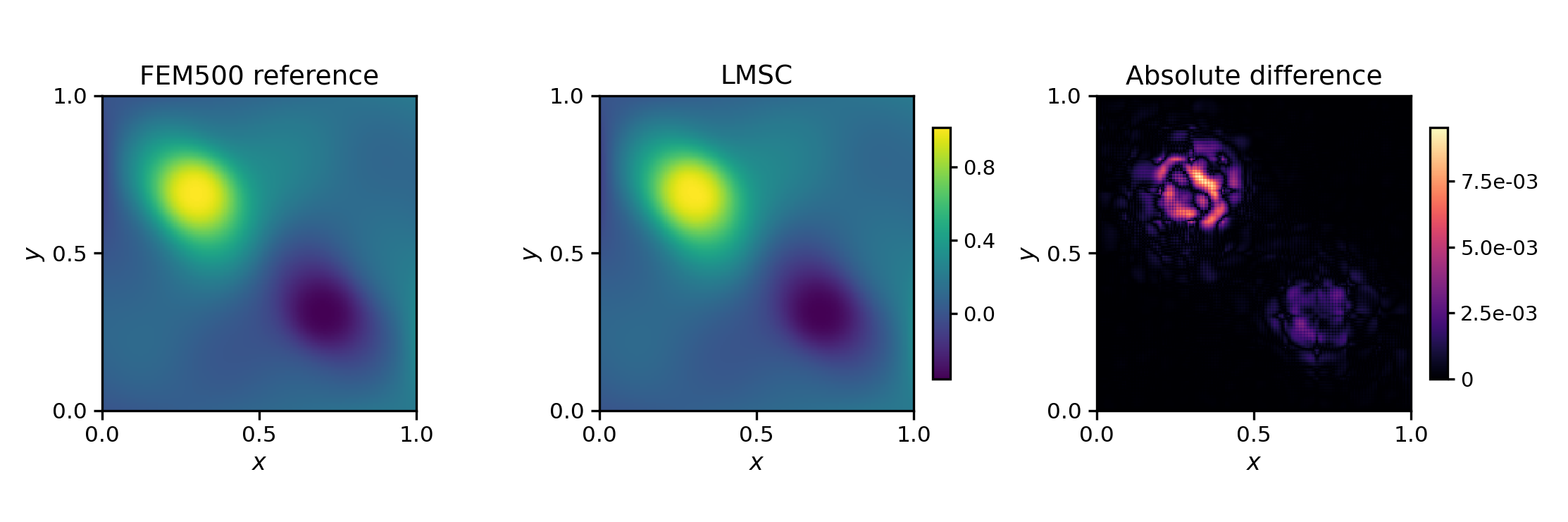}
\caption{Problem III: FEM500 reference, \methodname{} field, and pointwise absolute
difference.}
\label{fig:problem3-main}
\end{figure}

Figure~\ref{fig:problem3-main} compares the reconstructed fields.
Table~\ref{tab:problem3-main} shows that \methodname{} has smaller $L^2$ and $H^1$-seminorm errors than FEM50 with fewer globally coupled free unknowns.

\FloatBarrier

The solver takes 22 quasi-Newton updates and reaches Euclidean residual $1.09\times10^{-10}$ and energy-dual residual $6.79\times10^{-11}$. Although the learned trace solve satisfies both stopping criteria, the $H^1$-seminorm error remains $35.5\%$ above FEM100, showing a larger accuracy gap than in Problems I and II.

\paragraph{Online timing.}
The timing tests use $A_-$ and $f_-$ from Problem I, with nonhomogeneous Dirichlet data sampled from the family in Section~\ref{sec:boundary-reuse}. Table~\ref{tab:matched-gpu-scaling} reports 30 queries at each discretization. Both methods use one RTX 5880 Ada GPU, the same coarse FEM initializer, and three Gauss points per coordinate direction.
\methodname{} uses the solver in Section~\ref{sec:algorithm}. Global FEM linear systems are solved by matrix-free, Jacobi-preconditioned conjugate gradients, with at most 500 iterations and a residual-dependent relative tolerance. Timings include initialization, solution, reconstruction, full-field transfer, and residual acceptance checks.

\begin{table}[!htb]
\centering
\caption{Online solution times for 30 boundary queries. Values are medians with interquartile ranges.}
\label{tab:matched-gpu-scaling}
\small
\begin{tabular}{@{}rrrrrr@{}}
\toprule
$M$ & \methodname{} free & FEM free & \methodname{} (s) & Global FEM (s) & Speedup\\
\midrule
10 & 1701 & 9801 & $0.1995\ (0.1981,0.2059)$
& $0.2257\ (0.2158,0.2303)$ & $1.13$\\
20 & 7201 & 39601 & $0.5197\ (0.5078,0.5934)$
& $0.7521\ (0.7399,0.7683)$ & $1.45$\\
25 & 11376 & 62001 & $0.8038\ (0.7614,0.9251)$
& $1.2182\ (1.2141,1.2355)$ & $1.52$\\
\bottomrule
\end{tabular}
\end{table}

The speedup increases from 1.13 to 1.52 over the tested resolutions, although the runtime savings remain smaller than the reduction in globally coupled unknowns. 
All 90 \methodname{} queries satisfy both stopping conditions. 
For these timed queries, the $95$th-percentile $H^1$-seminorm differences from the matched global FEM solutions are $8.369\times10^{-3}$, $5.104\times10^{-3}$, and $5.902\times10^{-3}$ for $M=10,20,25$, respectively.

\subsection{Numerical diagnostics for the error estimate}
\label{sec:error-diagnostics}
\label{sec:diagnostics-stability}

For Problem I, we examine mesh convergence, dependence on local
training accuracy, and the error estimates. All field errors below concern
the conforming reconstruction and are measured against the exact solution.

\paragraph{Mesh convergence.}
The partition has $M$ subdomains per coordinate direction, with
$H=1/M$ and $h=H/10$. Thus each subdomain contains $10\times10$ fine cells,
and the global fine grid has $10M\times10M$ cells. A local map is trained
for each discretization. Table~\ref{tab:coupled} reports the resulting
field errors.

\begin{table}[!htb]
\centering
\caption{Problem I. Mesh refinement with ten fine cells per
subdomain direction.}
\label{tab:coupled}
\begin{tabular}{@{}rrrrr@{}}
\toprule
$M$ & $H$ & $h$ & $L^2$ error & $H^1$-seminorm error\\
\midrule
5  & 0.2000 & 0.0200 & $2.098\times10^{-3}$ & $6.237\times10^{-2}$\\
8  & 0.1250 & 0.0125 & $1.520\times10^{-4}$ & $2.707\times10^{-2}$\\
10 & 0.1000 & 0.0100 & $1.013\times10^{-4}$ & $2.161\times10^{-2}$\\
12 & 0.0833 & 0.0083 & $6.185\times10^{-5}$ & $1.819\times10^{-2}$\\
16 & 0.0625 & 0.0063 & $2.994\times10^{-5}$ & $1.305\times10^{-2}$\\
20 & 0.0500 & 0.0050 & $1.953\times10^{-5}$ & $9.281\times10^{-3}$\\
\bottomrule
\end{tabular}
\end{table}

The reported errors decrease under mesh refinement with $H/h=10$.
Since each mesh uses a separately trained map, this trend
reflects refinement combined with retraining. Excluding $M=5$, the fitted $L^2$ and $H^1$-seminorm rates are
$2.31$ and $1.15$. The latter is consistent with the conditional conclusion of
Corollary~\ref{cor:convergence}. The $L^2$ rate is empirical.

\paragraph{Local training accuracy.}
Table~\ref{tab:model-quality} fixes $M=10$, $h=0.01$, and
$K_{\rm edge}=11$. Only the number of local training updates changes.

\begin{table}[!htb]
\centering
\caption{Problem I. Dependence on local training accuracy at
fixed discretization.}
\label{tab:model-quality}
\small
\begin{tabular}{@{}rcccc@{}}
\toprule
\shortstack{Training\\updates} &
\shortstack{Local error\\$\elearnpt{\lambda_\theta}$} &
\shortstack{Residual discrepancy\\$\erespt{\lambda_\theta}$} &
\shortstack{Trace error\\$\norm{\lambda_\theta-\lambda_h}_{\Lambda,h}$} &
\shortstack{Field $H^1$-seminorm\\error}\\
\midrule
10,000  & $1.791\times10^{-2}$ & $1.424\times10^{-2}$ &
          $1.148\times10^{-2}$ & $3.009\times10^{-2}$\\
30,000  & $9.498\times10^{-3}$ & $6.907\times10^{-3}$ &
          $4.623\times10^{-3}$ & $2.294\times10^{-2}$\\
100,000 & $7.202\times10^{-3}$ & $6.725\times10^{-3}$ &
          $2.836\times10^{-3}$ & $2.161\times10^{-2}$\\
\bottomrule
\end{tabular}
\end{table}

Beyond $30{,}000$ training updates, the local and trace errors
continue to decrease while the residual discrepancy changes little.
This is consistent with the residual bound, which also
depends on reconstruction sensitivity.

\paragraph{Error groups and trace estimate.}

The first three diagnostic columns in Table~\ref{tab:diagnostics-refined} correspond to Definition~\ref{def:three-error-groups}, with $\EFEM=h|u|_{H^2}$. Exact local FEM solves at the returned trace $\lambda_\theta$ give $\Eloc$ and $\Rh(\lambda_\theta)$.
If $\delta r$ is the free coefficient vector of $\Rt(\lambda_\theta)-\Rh(\lambda_\theta)$, we compute $\erespt{\lambda_\theta}=(\delta r^TG_f^{-1}\delta r)^{1/2}$ using $G_f$ from \eqref{eq:free-energy-dual-norm}. For the global group, we use
\begin{equation*}
  \widehat{\mathcal E}_{\mathrm{glob}} =\widehat{\varepsilon}_{\mathrm{quad}} +\erespt{\lambda_\theta}+\etas.
\end{equation*}
We estimate $\widehat{\varepsilon}_{\mathrm{quad}}$ by comparing the load and nonlinear form at $I_hu$ using three and ten Gauss points per coordinate direction on each fine cell. The estimate is the sum of the two dual defects, evaluated using the global unit-coefficient $Q_1$ stiffness matrix.
These are unweighted groups, not independent error components or the fully weighted bound of Theorem~\ref{thm:main}. The interpolation constant $C_I$ is not evaluated.

The last three columns report the trace error, its upper bound
from \eqref{eq:trace-error}, and the ratio of the bound to the error.
Here $\lambda_h$ is the trace of the matched global FEM solution, and the error uses the harmonic-lifting norm. The ratio is reported for nonzero trace error.

\begin{table}[!ht]
\centering
\caption{Problem I. Unweighted error groups and trace-bound
comparison. Fitted rates exclude $M=5$.}
\label{tab:diagnostics-refined}
\smallskip
\small
\setlength{\tabcolsep}{3pt}
\begin{tabular}{@{}rrrrrrr@{}}
\toprule
$M$ & $\EFEM$ & $\Eloc$
& $\widehat{\mathcal E}_{\mathrm{glob}}$
& \shortstack{Trace error\\$\norm{\lambda_\theta-\lambda_h}_{\Lambda,h}$}
& \shortstack{Trace bound\\$\dfrac{\erespt{\lambda_\theta}+\etas}{m}$}
& Bound/error\\[4pt]
\midrule
5 & $1.709\times10^{-1}$ & $2.681\times10^{-2}$
  & $5.150\times10^{-2}$ & $3.518\times10^{-2}$
  & $1.030\times10^{-1}$ & 2.93\\
8 & $1.068\times10^{-1}$ & $9.427\times10^{-3}$
  & $1.090\times10^{-2}$ & $4.577\times10^{-3}$
  & $2.179\times10^{-2}$ & 4.76\\
10 & $8.547\times10^{-2}$ & $7.202\times10^{-3}$
   & $6.725\times10^{-3}$ & $2.836\times10^{-3}$
   & $1.345\times10^{-2}$ & 4.74\\
12 & $7.123\times10^{-2}$ & $5.851\times10^{-3}$
   & $5.158\times10^{-3}$ & $2.226\times10^{-3}$
   & $1.032\times10^{-2}$ & 4.63\\
16 & $5.342\times10^{-2}$ & $3.927\times10^{-3}$
   & $2.515\times10^{-3}$ & $1.612\times10^{-3}$
   & $5.029\times10^{-3}$ & 3.12\\
20 & $4.274\times10^{-2}$ & $3.046\times10^{-3}$
   & $1.968\times10^{-3}$ & $1.162\times10^{-3}$
   & $3.936\times10^{-3}$ & 3.39\\
\midrule
Rate & 1.00 & 1.25 & 1.92 & -- & -- & --\\
\bottomrule
\end{tabular}
\end{table}

Table~\ref{tab:diagnostics-refined} shows that the trace bound
holds at every tested refinement level. The residual discrepancy dominates
the global group. At $M=10$, it is $6.725\times10^{-3}$, compared with
$\widehat{\varepsilon}_{\mathrm{quad}}=6.871\times10^{-10}$ and
$\etas=1.67\times10^{-11}$.

\begin{figure}[!htb]
\centering
\safegraphics[width=0.96\linewidth]{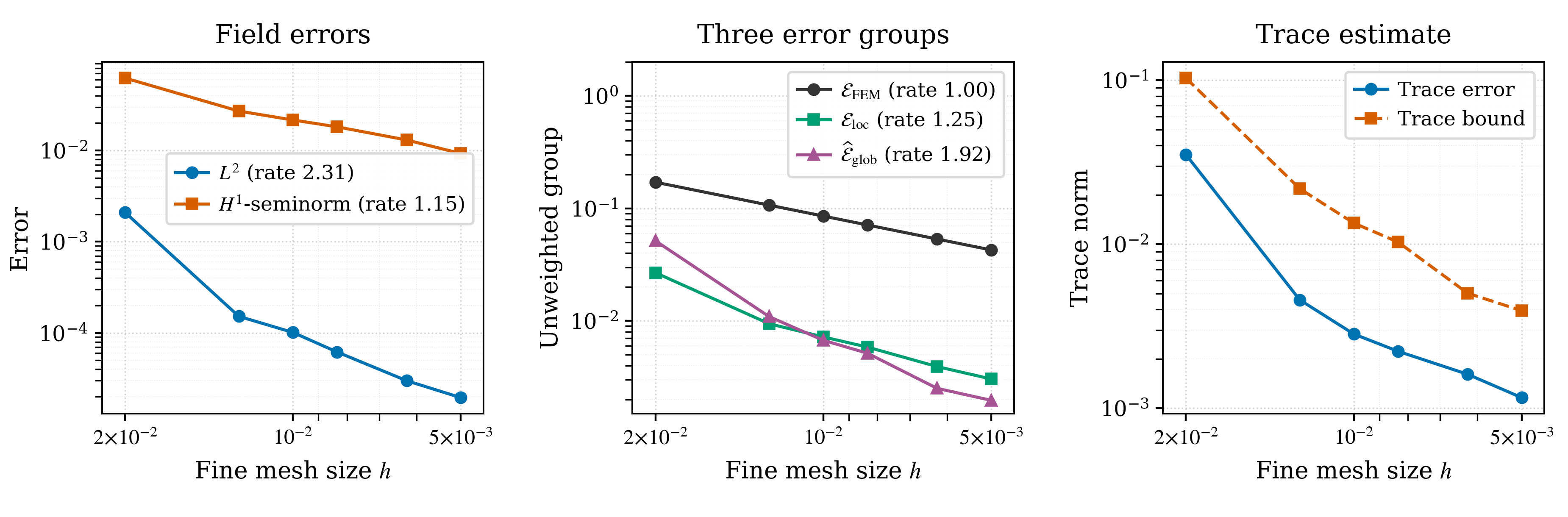}
\caption{Problem I refinement diagnostics.  Rates in the first two panels
are fitted without $M=5$. The right panel compares the trace
error with the bound in \eqref{eq:trace-error}.}
\label{fig:problem1-convergence-diagnostics}
\end{figure}

Figure~\ref{fig:problem1-convergence-diagnostics} summarizes
field convergence, the three error groups, and the trace estimate.

\FloatBarrier

\subsection{Comparison of learned interface equations}
\label{sec:learned-dtn-reference}

For Problem I at $M=10$, Table~\ref{tab:learned-dtn-reference} compares \methodname{} with two alternative interface equations. The NOEM-inspired equation \cite{OuyangEtAl2026} differentiates the energy formed from $\Phi_-$ and the continuous evaluator $\mathcal U_{\theta,K}$, rather than its nodal $Q_1$ reconstruction.
The energy uses five Gauss points per coordinate direction on each fine cell. Its stationarity equation is solved by damped Newton, using the same frozen local map, trace space, and initial trace as \methodname{}.
Using the same reconstruction and discrete energy would make the two residual constructions coincide.

The Schur-corrected learned-DtN equation \cite{LingYingZhou2026} learns the difference between the exact nonlinear condensed residual and the linear FEM Schur residual with diffusion coefficient $5$. 
It uses the same training data, update count, and batch size as \methodname{}. These are controlled comparisons, not reproductions of the published methods.

\begin{table}[!ht]
\centering
\caption{Comparison of three learned interface equations at $M=10$.}
\label{tab:learned-dtn-reference}
\footnotesize
\setlength{\tabcolsep}{3pt}
\begin{tabular}{@{}llrrrr@{}}
\toprule
Method & Learned object & Parameters &
\shortstack{Rel.\ trace\\$\ell^2$ error} & $L^2$ error &
\shortstack{$H^1$-seminorm\\error}\\
\midrule
\methodname{} & Local nodal field & $1.853\times10^6$ &
$1.027\times10^{-4}$ & $1.013\times10^{-4}$ & $2.161\times10^{-2}$\\
Continuous energy & Local nodal field (same frozen map) & $1.853\times10^6$ &
$2.636\times10^{-4}$ & $1.383\times10^{-4}$ & $2.227\times10^{-2}$\\
Schur-corrected DtN & DtN correction & $1.751\times10^6$ &
$1.717\times10^{-3}$ & $8.974\times10^{-4}$ & $2.689\times10^{-2}$\\
\bottomrule
\end{tabular}
\end{table}

Trace errors use the relative Euclidean $\ell^2$ norm.
Field errors use conforming $Q_1$ reconstructions, with exact local FEM
recovery for the DtN method. The table therefore compares accuracy, not
online cost. \methodname{} gives the smallest errors in this test.

\subsection{Parameterized families of local Dirichlet maps}
\label{sec:reuse}

\paragraph{Boundary-data reuse.}
\label{sec:boundary-reuse}

With the coefficient, source, and local map $S_{K,h,\theta}$
fixed, we vary the exterior Dirichlet data:
\begin{equation*}
 g_{\mu}(x,y)=a_{\mu}\sum_{j=1}^{8}c_{\mu,j}
 \cos(k_j\pi x)\cos(\ell_j\pi y). 
\end{equation*}
Table~\ref{tab:boundary-reuse} reports 100 independent queries, each initialized by a coarse FEM solve without new local training data or parameter updates.

\begin{table}[!ht]
\centering
\caption{Conforming-field errors against FEM500 for 100 unseen
boundary conditions.}
\label{tab:boundary-reuse}
\small
\setlength{\tabcolsep}{3pt}
\begin{tabular}{@{}lrrrr@{}}
\toprule
& \multicolumn{2}{c}{$L^2$ error} &
  \multicolumn{2}{c}{$H^1$-seminorm error}\\
Method & Median & 95th pct. & Median & 95th pct.\\
\midrule
\methodname{} & $9.902\times10^{-5}$ & $1.053\times10^{-4}$
       & $2.149\times10^{-2}$ & $2.261\times10^{-2}$\\
$Q_1$, $h=1/100$ & $7.168\times10^{-5}$ & $7.607\times10^{-5}$
       & $2.001\times10^{-2}$ & $2.102\times10^{-2}$\\
\bottomrule
\end{tabular}
\end{table}

The $95$th-percentile $H^1$-seminorm error is only $5.2\%$
above the median, indicating limited upper-tail growth
and supporting reuse within the sampled boundary-data family.

\paragraph{Coefficient-conditioned reuse.}
\label{sec:coefficient-conditioned-reuse}

We construct a single parameterized local map
$S_{K,h,\theta}^c$ for the family
\begin{equation}
 -\nabla\!\cdot\!\left(
 \left[1+\frac{c}{1+\lvert\nabla u\rvert^2}\right]\nabla u
 \right)=f_{\rm ref},
 \qquad 0\le c\le7,
 \label{eq:coefficient-conditioned-family}
\end{equation}
Here $f_{\rm ref}$ is manufactured at $c=4$ and then held fixed.
Training uses the integer coefficients $c=0,1,\ldots,6$,
and midpoint validation selects the checkpoint.
The network uses the architecture in Section~\ref{sec:test-problems}, with trunk input $(\widehat x,g_K,(c-3)/3)$ and unchanged widths. The same 512 boundary traces per subdomain are used at each training coefficient, sampled as $\lambda_K=a(\zeta_K+\beta)$, where $\zeta_K$ is as in Section~\ref{sec:test-problems}, $a$ is log-uniform on $[0.1,1.5]$, and $\beta\sim\mathcal N(0,0.5^2)$. Training otherwise follows the baseline.

We evaluate the frozen map at $c=0,0.5,\ldots,7$. The values $c=6.5,7$ test extrapolation beyond the training range $[0,6]$.
For this family, $m(c)=1-c/8$ and $L(c)=1+c$, so Corollary~\ref{cor:parameter-uniform}
applies on $0\le c\le7$ with $m_*=1/8$ and $L^*=8$.  Each reference is a
coefficient-matched FEM100 solve.  The \methodname{} discretization remains $M=10$, $K_{\rm edge}=11$, with 1701 free trace unknowns.

\begin{table}[!ht]
\centering
\caption{Selected interpolation and extrapolation coefficients for one frozen coefficient-conditioned map.
The last two columns are relative differences from FEM100.}
\label{tab:coefficient-conditioned-reuse}
\small
\setlength{\tabcolsep}{2pt}
\begin{tabular}{@{}rcrrrrrrr@{}}
\toprule
$c$ & Regime & $\Eloc$ & $e_{\rm res}$ & $\eta_{\rm solve}$ &
Trace & Bound & $L^2$ (\%) & \shortstack{$H^1$-seminorm(\%)}\\
\midrule
0.5 & interp. & $2.163\times10^{-2}$ & $8.523\times10^{-3}$ & $7.41\times10^{-11}$
    & $7.622\times10^{-3}$ & $9.091\times10^{-3}$ & 0.0387 & 0.648\\
3.5 & interp. & $2.219\times10^{-2}$ & $2.139\times10^{-2}$ & $6.21\times10^{-11}$
    & $1.008\times10^{-2}$ & $3.803\times10^{-2}$ & 0.0585 & 0.979\\
5.5 & interp. & $1.992\times10^{-2}$ & $2.530\times10^{-2}$ & $1.24\times10^{-10}$
    & $7.949\times10^{-3}$ & $8.096\times10^{-2}$ & 0.108 & 2.038\\
7.0 & extrap. & $1.751\times10^{-2}$ & $3.604\times10^{-2}$ & $6.50\times10^{-11}$
    & $6.432\times10^{-3}$ & $2.883\times10^{-1}$ & 0.158 & 2.991\\
\bottomrule
\end{tabular}
\end{table}

Here ``Trace'' is $\norm{\lambda_\theta-\lambda_h}_{\Lambda,h}$ and
``Bound'' is $m(c)^{-1}(e_{\rm res}+\eta_{\rm solve})$.  The estimate holds at all 15
coefficients and its effectivity ranges from 1.00 to 44.8.  The latter value
reflects the factor $m(c)^{-1}$ near $c=7$.  All 15 solves satisfy both stopping conditions in
13--20 quasi-Newton updates.

At $c=4$, the $H^1$-seminorm error against the exact solution
increases from $2.161\times10^{-2}$ for the specialized map to
$3.064\times10^{-2}$ for the coefficient-conditioned map.
The relative FEM100 quantities in Table~\ref{tab:coefficient-conditioned-reuse}
are discretization differences, not PDE errors.

\FloatBarrier
\section{Conclusion}
\label{sec:conclusion}

\methodname{} approximates the local nonlinear solves in finite element static condensation by a learned solution map. Exact preservation of boundary values makes the assembled reconstruction conforming. The interface equation tests the FEM residual against variations of this reconstruction. With exact local maps, the method recovers fine-grid FEM with the same numerical quadrature.

Using strong monotonicity, we derive a conditional bound on the
solution error that separates the effects of discretization,
local learning, and global coupling. Controlled reconstruction sensitivity transfers local map accuracy to control of the residual discrepancy. The estimate applies directly to computed traces satisfying the
prescribed residual tolerance, without requiring an exact root
of the learned interface equation.

Numerical experiments on two-dimensional potential problems show
that LMSC achieves accuracy close to that of fine-grid FEM at the
tested resolutions while using fewer globally coupled unknowns. Online speedups are also observed in comparisons with fine-grid
FEM using matched spatial discretizations. Reuse tests cover varying boundary data at fixed physics and a scalar coefficient family with fixed source. Future work will focus on developing solvers for nonsymmetric
systems arising from non-potential problems, extending the learned
maps to varying source terms and geometries, handling nonmatching
interfaces, and conducting larger-scale tests in two and three dimensions.

\section*{Acknowledgement}

The work is partially supported by Hong Kong RGC General Research Fund
(Projects: 14305624, 14305423, 14304525).


\bibliographystyle{unsrt}
\begingroup
\small
\bibliography{references}
\endgroup




\end{document}